\documentclass[10pt,letterpaper,reqno]{amsart}
\usepackage[T1]{fontenc}
\usepackage[utf8]{inputenc}
\usepackage{lmodern,amssymb,mathtools}
\usepackage{microtype}
\usepackage[unicode,hidelinks,bookmarksopen,bookmarksopenlevel=1]{hyperref}
\hypersetup{pdftitle={Functional characterizations of expansive measures},
 pdfauthor={V. F. Sirvent and H. Villavicencio}}
\newcommand{\orb}{\mathcal O}
\newcommand{\dd}{\,\mathrm d}
\DeclareMathOperator{\diam}{diam}
\allowdisplaybreaks[1]
\newtheorem{main}{Theorem}

\newtheorem{prop}{Proposition}[section]
\newtheorem{lemma}[prop]{Lemma}
\newtheorem{cor}[prop]{Corollary}
\theoremstyle{definition}
\newtheorem{definition}[prop]{Definition}
\newtheorem{remark}[prop]{Remark}
\numberwithin{equation}{section}
\newcommand{\R}{\mathbb R}
\newcommand{\T}{\mathbb T}
\newcommand{\Z}{\mathbb Z}
\newcommand{\HH}{\mathcal H}
\newcommand{\UU}{\mathcal U}
\newcommand{\one}{\mathbf 1}
\newcommand{\ph}{\varphi}
\newcommand{\mm}{\mu^{2}}
\newcommand{\norm}[1]{\left\lVert #1\right\rVert}
\newcommand{\mubar}{\overline\mu}
\DeclareMathOperator{\Lip}{Lip}
\DeclareMathOperator{\supp}{supp}
\DeclareMathOperator{\Fix}{Fix}
\begin{document}
\title[Functional characterizations of expansive measures]{Functional characterizations\\ of expansive measures}
\author[V. F. Sirvent]{V. F. Sirvent}
\address[V. F. Sirvent]{Departamento de Matemáticas, Universidad Católica del Norte, Antofagasta, Chile}
\email{victor.sirvent@ucn.cl}
\author[H. Villavicencio]{H. Villavicencio}
\address[H. Villavicencio]{Instituto de Matemática y Ciencias Afines (IMCA), Facultad de Ciencias, Universidad Nacional de Ingeniería, Lima, Perú}
\email{hvillavicencio@imca.edu.pe}

\begin{abstract}
We characterize expansive measures for homeomorphisms of compact metric spaces using continuous symmetric functions of two variables that satisfy a functional equation near the diagonal and whose zero sets have measure zero for the corresponding product measure. For flows, we obtain an analogous characterization using time reparametrizations, provided that the support of the measure is contained in a compact invariant set without singularities. We also show that every potential for a homeomorphism extends to its suspension with constant roof function 1. Near the diagonal, this extension is unique among those satisfying the corresponding functional equation both with and without time reparametrizations. Finally, we associate a Lyapunov function of Lewowicz type to each potential and construct such a function on the Lorenz attractor using only the first coordinate.
\end{abstract}
\maketitle

\section{Introduction}

Lewowicz \cite{Lew} characterized expansive homeomorphisms by means of Lyapunov functions. Fathi \cite{Fathi} obtained adapted metrics for these homeomorphisms. Later Artigue \cite{Self} proved that an expansive homeomorphism $f$ of a compact metric space admits a compatible metric $D$ such that, for some $a>1$,
\[
 \max\{D(f(x),f(y)),D(f^{-1}(x),f^{-1}(y))\}=aD(x,y)
\]
whenever $x$ and $y$ are sufficiently close. See also \cite{Cat}.

A measure is expansive for a homeomorphism if the dynamical balls of some fixed radius have measure zero \cite{AM,MS}. Does the above equality characterize expansive measures when $D$ is replaced by a continuous symmetric function whose zero set has product measure zero? In this paper we give an affirmative answer.

For flows one must take into account changes of time \cite{CM}. For instance, on $[0,1]\times\T$, where $\T=\R/\Z$, consider $\ph_t(s,\theta)=(s,\theta+(1+s)t)$ \cite[Example 2.4]{Kin}. Points of radii $s,s'$ maintain their angular difference if the second time is $(1+s)t/(1+s')$. In the functional equation for flows we minimize over changes of time in each direction.

In both cases every solution gives a Lyapunov function. Near the diagonal its least increment is positive precisely where the solution is positive.

Carrasco-Olivera and Morales \cite[Theorem 2.4]{CM} proved that a measure is expansive for a homeomorphism if and only if its suspension is expansive for some continuous positive roof. For the unit suspension we ask which potentials restrict to potentials on the section and whether this restriction determines them.

\section{Statement of the results}\label{statements}

Throughout this paper $(X,d)$ denotes a compact metric space and
$\mathcal M(X)$ the set of Borel probability measures on $X$.
Given $\mu\in\mathcal M(X)$, we write $\mu^2=\mu\otimes\mu$. 

Fix $a>1$. For any real-valued function $H$ on $X^2$, we denote
by $Z(H)=H^{-1}(0)$ its zero set. Also, for $r>0$, we write
$U_r=\{(x,y)\in X^2:d(x,y)\leq r\}$. We denote by $\|\cdot\|_\infty$ the supremum norm.

We begin our study with the case of homeomorphisms.
Let $f:X\to X$ be a homeomorphism. Recall that the dynamical ball
of radius $r>0$ centered at $x\in X$ is defined by
\[
 \Gamma_r^f(x)=\{y\in X:d(f^n(x),f^n(y))\leq r,\ \forall n\in\Z\}.
\]
We say that $f$ is expansive if there exists $r>0$ such that
$\Gamma_r^f(x)=\{x\}$ for every $x\in X$ \cite{Utz}.
In the measure-theoretic setting, following \cite{AM,MS},
we say that $\mu\in\mathcal M(X)$ is \emph{expansive} for $f$
if there exists $r>0$ such that
\[
 \mu(\Gamma_r^f(x))=0,\qquad \forall x\in X.
\]
Such an $r$ is called an expansivity constant of $\mu$.

In order to state our first result, we introduce the following
definition. Hereafter, we write $T=f\times f$.

\begin{definition}\label{defA}
A continuous symmetric function $H:X^2\to[0,\infty)$ is called
an \emph{$a$-potential} for $f$ if there exists $r>0$ such that
\begin{equation*}\tag{A}\label{eqA}
 \max\{H(Tz),H(T^{-1}z)\}=aH(z),\qquad z\in U_r.
\end{equation*}
\end{definition}

Our first result gives a characterization of expansive measures
for homeomorphisms in terms of $a$-potentials.

\begin{main}\label{mainA}
A measure $\mu$ is expansive for $f$ if and only if $f$ admits
an $a$-potential $H$ with $\mm(Z(H))=0$.
\end{main}

We now turn our attention to the case of flows. In order to
state our second result, let us first recall the notion of an
expansive measure for a flow introduced by Carrasco-Olivera
and Morales \cite{CM}.

Let $\ph:\R\times X\to X$ be a continuous flow. We denote by
$\Fix(\ph)$ the set of singularities of $\ph$, i.e.,
\[
 \Fix(\ph)=\{x\in X:\ph_t(x)=x,\ \forall t\in\R\}.
\]
Consider the family of continuous functions
\[
 \HH=\{h\in C(\R,\R):h(0)=0\}.
\]
Given $\mathcal F\subset\HH$, $x\in X$ and $r>0$, we define
\[
 \Gamma^\ph_r(x,\mathcal F)=
 \{y\in X:\exists h\in\mathcal F,\
 d(\ph_t(x),\ph_{h(t)}(y))\leq r,\ \forall t\in\R\}.
\]

We say that $\mu\in\mathcal M(X)$ is \emph{expansive} for
$\ph$ if there exists $r>0$ such that
\[
 \mu(\Gamma^\ph_r(x,\HH))=0,\qquad \forall x\in X.
\]
Here, given $A\subset X$, by $\mu(A)=0$ we mean that every
Borel subset of $A$ has measure zero. See also
\cite{PRT,VF,VM}.

A natural question is whether a characterization similar to
that given in Theorem~\ref{mainA} holds for flows. In this
case, however, we have to take into account the changes of
time appearing in the definition of expansive measures.

For this purpose, given $z=(x,y)\in X^2$ and $t,v\in\R$,
we write
\[
 z(t,v)=(\ph_{t+v}(x),\ph_{t-v}(y)).
\]
Thus, we allow the two points to move along their respective
orbits for different lengths of time.

Given a continuous function $F:X^2\to[0,\infty)$,
$\tau>0$, $0\leq\kappa<1$ and $\sigma=\pm1$, we put
\begin{equation}\label{change}
 M^\tau_{\sigma,\kappa}F(z)=
 \min_{|v|\leq\kappa\tau}F(z(\sigma\tau,v)).
\end{equation}
Observe that for $\kappa=0$ both points move for the same
time. Whenever $\kappa$ is fixed, we shall simply write
$M^\tau_\sigma$ instead of $M^\tau_{\sigma,\kappa}$.

With this notation, we introduce the following definition.

\begin{definition}\label{defB}
A continuous symmetric function $F:X^2\to[0,\infty)$ is
called an \emph{$a$-potential} for $\ph$ with parameter
$\kappa$ if there exist $\rho,\tau_0>0$ such that
\begin{equation*}\tag{B}\label{eqB}
 \max\{M^\tau_{+,\kappa}F(z),M^\tau_{-,\kappa}F(z)\}
 =a^\tau F(z)
\end{equation*}
for every $z\in U_\rho$ and every $0<\tau\leq\tau_0$.
\end{definition}

We are now in a position to state our second result.

\begin{main}\label{mainB}
Suppose that $\supp\mu$ is contained in a compact invariant
set without singularities. Let $0<\kappa<1$. Then $\mu$ is
expansive for $\ph$ if and only if $\ph$ admits an
$a$-potential $F$ with parameter $\kappa$ and
$\mm(Z(F))=0$.
\end{main}

As a consequence of Theorem~\ref{mainB}, we obtain the following
characterization of expansive measures whose supports are
invariant under the flow.

\begin{cor}\label{sing}
Let $\supp\mu$ be invariant and $0<\kappa<1$. Then $\mu$ is
expansive for $\ph$ if and only if
$\supp\mu\cap\Fix(\ph)=\varnothing$ and $\ph$ admits an
$a$-potential $F$ with parameter $\kappa$ and $\mm(Z(F))=0$.
\end{cor}

Our last main result deals with suspension flows. Having
obtained the above characterizations, it is natural to ask
whether there is any relationship between the $a$-potentials
of a homeomorphism and those of its suspension flow.

In order to state this result, let $S$ be the suspension of
$f$ with constant roof function equal to one, $\psi$ its
suspension flow and $i:X\to S$ the inclusion of the section
given by $i(x)=[x,0]$.

Given a function $F:S^2\to[0,\infty)$, its restriction to
the section is the function $H:X^2\to[0,\infty)$ defined by
\[
 H(x,y)=F(i(x),i(y)),\qquad x,y\in X.
\]

Fix $0<\kappa<1$. We say that $F$ is an $a$-potential for
$\psi$ \emph{with and without changes of time} if it satisfies
Definition~\ref{defB} for both parameters $\kappa$ and $0$,
respectively.

With this terminology, our last theorem reads as follows.

\begin{main}\label{mainC}
A function is an $a$-potential for $f$ if and only if it is
the restriction to the section of an $a$-potential for $\psi$
valid with and without changes of time. Any two such
extensions agree near the diagonal.
\end{main}

Thus, identifying functions which agree in a neighborhood
of the diagonal, we obtain a one-to-one correspondence
between both classes of potentials. Moreover, as we shall
see in the proof of Theorem~\ref{mainC}, for $x,y$ sufficiently
close and $0\leq s\leq1$, the extension is given by
\begin{equation*}\tag{C}\label{eqC}
 F([x,s],[y,s])=
 \max\{a^{-s}H(x,y),a^{s-1}H(f(x),f(y))\}.
\end{equation*}

In view of Theorems~\ref{mainA} and~\ref{mainB}, it is also
natural to ask under which conditions the above extension
can be chosen so that its zero set has zero product measure.

For this purpose, let $\mubar$ be the suspension of $\mu$,
i.e., the image of $\mu\otimes ds$ under the map
$(x,s)\mapsto[x,s]$, where $0\leq s<1$.

For invariant measures we have the following result.

\begin{cor}\label{invC}
Let $\mu$ be $f$-invariant and $H$ an $a$-potential for $f$.
There is an extension $F$ as in Theorem~\ref{mainC} with
$\mubar^2(Z(F))=0$ if and only if
$\mm(Z(H)\cap U_\epsilon)=0$ for some $\epsilon>0$.
\end{cor}

The proofs of Theorems~\ref{mainA}, \ref{mainB} and
\ref{mainC} are given in Sections~\ref{discrete},
\ref{flows} and~\ref{suspensions}, respectively.
In Section~\ref{examples} we show how to obtain
Lyapunov functions of Lewowicz type from the potentials
introduced above and provide some examples.
Finally, in Section~\ref{singular} we consider the
Lorenz attractor.

\section{Proof of Theorem A}\label{discrete}

We begin by recalling a characterization of expansive
measures which will be useful in the proof of
Theorem~\ref{mainA}.

Given $r>0$, let
\[
 E_r=\bigcap_{j\in\Z}T^{-j}U_r
 =\{(x,y)\in X^2:y\in\Gamma_r^f(x)\}.
\]
Observe that $E_r$ is a compact $T$-invariant subset
of $X^2$.

By the characterization of pairwise sensitivity given
in \cite[Lemma 2.1]{Mor} (see also \cite{CJ}), we have
\begin{equation}\label{pairs}
 \mu\text{ is expansive for }f
 \quad\Longleftrightarrow\quad
 \mm(E_r)=0\text{ for some }r>0.
\end{equation}

We are now ready to prove our first theorem.

\begin{proof}[Proof of Theorem~\ref{mainA}]
Suppose that $\mu$ is expansive for $f$ and let $r>0$
be an expansivity constant of $\mu$.

Following the construction given by Artigue in
\cite[Theorem 2.3, equation (3)]{Self}, we consider
the following functions. For $t\in\R$ write
$t_+=\max\{t,0\}$ and put
\[
 q_r(x,y)=\min\{1,(d(x,y)-r)_+\}.
\]
Clearly, $q_r$ is continuous, symmetric and
$Z(q_r)=U_r$.

For each $a>1$, define
\begin{equation}\label{can}
 \Phi_{r,a}(z)=
 \sup_{j\in\Z}a^{-|j|}q_r(T^jz),
 \qquad z\in X^2.
\end{equation}

We claim that $\Phi_{r,a}$ is an $a$-potential for $f$
whose zero set has zero product measure.

Indeed, for each $N\in\mathbb N$, consider the
continuous symmetric function
\[
 \Phi_N(z)=\max_{|j|\leq N}
 a^{-|j|}q_r(T^jz).
\]
Since $0\leq q_r\leq1$, we have
\[
 \sup_{|j|>N}a^{-|j|}q_r(T^jz)
 \leq a^{-(N+1)}
\]
for every $z\in X^2$. Consequently,
\[
 0\leq\Phi_{r,a}(z)-\Phi_N(z)
 \leq a^{-(N+1)}.
\]
It follows that $\Phi_N$ converges uniformly to
$\Phi_{r,a}$ and hence $\Phi_{r,a}$ is continuous
and symmetric.

On the other hand, for $z=(x,y)\in X^2$, we have
\[
 \begin{aligned}
 \Phi_{r,a}(z)=0
 &\Longleftrightarrow
 q_r(T^jz)=0,\quad \forall j\in\Z\\
 &\Longleftrightarrow
 d(f^j(x),f^j(y))\leq r,\quad \forall j\in\Z\\
 &\Longleftrightarrow
 y\in\Gamma_r^f(x).
 \end{aligned}
\]
Thus $Z(\Phi_{r,a})=E_r$. Moreover, by Fubini's
theorem,
\[
 \begin{aligned}
 \mm(Z(\Phi_{r,a}))
 &=\mm(E_r)\\
 &=\int_X\mu(\Gamma_r^f(x))\,d\mu(x)\\
 &=0,
 \end{aligned}
\]
where the last equality follows from the choice of $r$.

It remains to prove that $\Phi_{r,a}$ satisfies
\eqref{eqA}. For this, let $z\in U_r$. By a change
of indices, we obtain
\[
 \begin{aligned}
 \Phi_{r,a}(Tz)
 &=\sup_{j\in\Z}a^{-|j|}q_r(T^{j+1}z)\\
 &=\sup_{j\in\Z}a^{-|j-1|}q_r(T^jz)
 \end{aligned}
\]
and similarly,
\[
 \Phi_{r,a}(T^{-1}z)
 =\sup_{j\in\Z}a^{-|j+1|}q_r(T^jz).
\]

Since $z\in U_r$, we have $q_r(z)=0$. Therefore
the term corresponding to $j=0$ can be omitted
in both expressions. Now, for every $j\ne0$,
\[
 \min\{|j-1|,|j+1|\}=|j|-1,
\]
and consequently,
\[
 \max\{a^{-|j-1|},a^{-|j+1|}\}
 =a^{1-|j|}.
\]
It follows that
\[
 \begin{aligned}
 &\max\{\Phi_{r,a}(Tz),\Phi_{r,a}(T^{-1}z)\}\\
 &\quad=\sup_{j\ne0}
 \max\{a^{-|j-1|},a^{-|j+1|}\}q_r(T^jz)\\
 &\quad=\sup_{j\ne0}a^{1-|j|}q_r(T^jz)\\
 &\quad=a\sup_{j\in\Z}a^{-|j|}q_r(T^jz)\\
 &\quad=a\Phi_{r,a}(z).
 \end{aligned}
\]
This proves the claim.

Conversely, suppose that $f$ admits an $a$-potential
$H$ such that $\mm(Z(H))=0$. Let $r>0$ be such that
\[
 \max\{H(Tz),H(T^{-1}z)\}=aH(z),
 \qquad z\in U_r.
\]

We claim that $E_r\subset Z(H)$. Indeed, since $E_r$
is compact and $H$ is continuous, there exists
$z_0\in E_r$ such that
\[
 H(z_0)=\max_{z\in E_r}H(z).
\]
By the invariance of $E_r$, both $Tz_0$ and
$T^{-1}z_0$ belong to $E_r$. Since $E_r\subset U_r$,
we obtain
\[
 \begin{aligned}
 aH(z_0)
 &=\max\{H(Tz_0),H(T^{-1}z_0)\}\\
 &\leq H(z_0).
 \end{aligned}
\]
As $a>1$ and $H$ is nonnegative, we conclude that
$H(z_0)=0$. Hence $H$ vanishes identically on $E_r$.

It follows that
\[
 \mm(E_r)\leq\mm(Z(H))=0.
\]
Therefore $\mu$ is expansive for $f$ by \eqref{pairs}.
\end{proof}

\section{Proof of Theorem B}\label{flows}

In order to prove Theorem~\ref{mainB}, we first establish
some auxiliary results concerning the reparametrizations
appearing in the definition of expansive measures for flows.

Given $b>1$, let
\[
 \begin{aligned}
 \HH_b&=\left\{h\in\HH:b^{-1}\leq\frac{h(t)-h(s)}{t-s}\leq b,\ \forall s<t\right\},\\
 E^\ph_{r,b}&=\{(x,y):y\in\Gamma^\ph_r(x,\HH_b)\}.
 \end{aligned}
\]
Each $h\in\HH_b$ is an increasing homeomorphism with $h^{-1}\in\HH_b$. Thus $E^\ph_{r,b}$ is symmetric. By the Arzelà--Ascoli theorem and a diagonal argument, $\HH_b$ is compact for uniform convergence on compact intervals. Hence $E^\ph_{r,b}$ is compact since it is the projection onto $X^2$ of the closed set
\[
 \bigcap_{t\in\R}\{(x,y,h)\in X^2\times\HH_b:d(\ph_t(x),\ph_{h(t)}(y))\leq r\}.
\]

We use the following version of the reduction of reparametrizations in \cite{PRT}.

\begin{lemma}\label{clocks}
Let $Y$ be a nonempty compact invariant subset of $X$ without singularities. Given $s>0$ and $b>1$, there exists $\gamma>0$ such that
\begin{equation}\label{reg}
 \Gamma^\ph_\gamma(x,\HH)\cap Y\subset\Gamma^\ph_s(x,\HH_b),\qquad\forall x\in X .
\end{equation}
For any flow and any $\mu\in\mathcal M(X)$,
\begin{equation}\label{root}
       \mu(\Gamma^\ph_{r/2}(x,\HH_{\sqrt b}))^2\leq\mm(E^\ph_{r,b}),
           \qquad\forall x\in X,\quad r>0.
\end{equation}
If $\supp\mu\subset Y$, then for each $b>1$, $\mu$ is expansive for $\ph$ if and only if $\mm(E^\ph_{r,b})=0$ for some $r>0$.
\end{lemma}

\begin{proof}
We claim that there exists $p_0>0$ such that $\ph_t(y)\ne y$ for all $y\in Y$ and $0<|t|\leq p_0$. Otherwise there are $y_n\to y$ in $Y$ and $t_n\downarrow0$ such that $\ph_{t_n}(y_n)=y_n$. For each $t\in\R$ choose $k_n\in\Z$ with $|k_nt_n-t|\leq t_n$. Then $\ph_t(y)=\lim_n\ph_{k_nt_n}(y_n)=y$, a contradiction.

Put $\omega(l)=\sup\{d(\ph_t(x),x):x\in X,\ |t|\leq l\}$. Choose
\[
 0<\eta<\min\{p_0,1-b^{-1},b-1\},\qquad \omega(2\eta)<s/2,\qquad
 m=\min_{\substack{y\in Y\\\sigma=\pm1}}d(\ph_{\sigma\eta}(y),y)>0.
\]
By compactness, there exists $0<\gamma<\min\{s/2,m/3\}$ such that
\[
 d(x,y)\leq\gamma\quad\Longrightarrow\quad
 d(\ph_v(x),\ph_v(y))<m/3,\qquad 0\leq v\leq1 .
\]
Let $y\in\Gamma^\ph_\gamma(x,\HH)\cap Y$ and take $h\in\HH$ such that $d(\ph_t(x),\ph_{h(t)}(y))\leq\gamma$ for all $t\in\R$. For $k\in\Z$ and $0\leq v\leq1$ put
\[
 e_k(v)=h(k+v)-h(k)-v .
\]
We claim that $|e_k(v)|<\eta$. In fact, if $|e_k(v)|=\eta$, then $\ph_{h(k)+v}(y)\in Y$ and
\[
 \begin{aligned}
 m&\leq d(\ph_{h(k+v)}(y),\ph_{h(k)+v}(y))\\
 &\leq d(\ph_{h(k+v)}(y),\ph_{k+v}(x))+
 d(\ph_v(\ph_k(x)),\ph_v(\ph_{h(k)}(y)))<\gamma+m/3<m.
 \end{aligned}
\]
The claim follows by continuity and $e_k(0)=0$. Define
\[
 g(k+v)=h(k)+v(h(k+1)-h(k)).
\]
Since $h(k+1)-h(k)=1+e_k(1)\in[b^{-1},b]$, $g\in\HH_b$. Moreover,
\[
 \begin{aligned}
 |g(k+v)-h(k+v)|&=|ve_k(1)-e_k(v)|\leq2\eta,\\
 d(\ph_t(x),\ph_{g(t)}(y))&\leq d(\ph_t(x),\ph_{h(t)}(y))+\omega(2\eta)<s.
 \end{aligned}
\]
This proves \eqref{reg}.

Let $y_i\in\Gamma^\ph_{r/2}(x,\HH_{\sqrt b})$ and let $h_i\in\HH_{\sqrt b}$ be the corresponding reparametrizations, $i=1,2$. Then $h=h_2\circ h_1^{-1}\in\HH_b$. For $s=h_1(t)$,
\[
 d(\ph_s(y_1),\ph_{h(s)}(y_2))
 \leq d(\ph_{h_1(t)}(y_1),\ph_t(x))+d(\ph_t(x),\ph_{h_2(t)}(y_2))\leq r.
\]
Hence $(y_1,y_2)\in E^\ph_{r,b}$, proving \eqref{root}.

If $r$ is an expansivity constant of $\mu$, then
$\mm(E^\ph_{r,b})=\int_X\mu(\Gamma^\ph_r(x,\HH_b))\,d\mu(x)=0$.
Conversely, suppose $\mm(E^\ph_{r,b})=0$ and $\mu(Y)=1$. Apply \eqref{reg} with $s=r/2$ and $\sqrt b$ in place of $b$. By \eqref{root}, for some $\gamma>0$,
\[
 \Gamma^\ph_\gamma(x,\HH)\subset (X\setminus Y)\cup\Gamma^\ph_{r/2}(x,\HH_{\sqrt b}),
 \qquad \mu(\Gamma^\ph_{r/2}(x,\HH_{\sqrt b}))=0
\]
for every $x\in X$. The set on the right of the inclusion is Borel and $\mu$-null. Hence $\mu$ is expansive for $\ph$.
\end{proof}

Our next step is to construct a potential associated to
the flow. For this purpose, it will be convenient to
consider a common time parameter for both orbits.

Fix $0<\kappa<1$ and put
\[
 b=\frac{1+\kappa}{1-\kappa}.
\]
Consider the family
\[
 \UU_\kappa=
 \{u:\R\to\R:u(0)=0,\ \Lip(u)\leq\kappa\}
\]
and denote by $\UU_\kappa^+$ the family of restrictions
of the elements of $\UU_\kappa$ to $[0,\infty)$.

Given $z=(x,y)\in X^2$ and $u\in\UU_\kappa$, we write
\[
 Z_u^z(t)=z(t,u(t))
 =(\ph_{t+u(t)}(x),\ph_{t-u(t)}(y)).
\]

Let $q:X^2\to[0,1]$ be a continuous symmetric function
vanishing in a neighborhood of the diagonal. For $a>1$
and $\sigma=\pm1$, define
\begin{equation}\label{tails}
 P_\sigma(z)=
 \inf_{u\in\UU_\kappa^+}
 \sup_{t\geq0}a^{-t}q(z(\sigma t,u(t))).
\end{equation}
Associated to these functions we consider
\[
 \Phi=\max\{P_+,P_-\},
 \qquad
 V=P_+-P_-.
\]

We have the following result.

\begin{lemma}\label{constructionflow}
The functions $P_+$ and $P_-$ are continuous, symmetric
and vanish on the diagonal. Moreover, the infimum
in \eqref{tails} is attained and
\begin{equation}\label{flowPhi}
 \Phi(z)=\min_{u\in\UU_\kappa}
 \sup_{t\in\R}a^{-|t|}q(Z_u^z(t)).
\end{equation}
In particular, if $q=q_r$, then
\begin{equation}\label{exactflow}
 Z(\Phi)=E^\ph_{r,b}.
\end{equation}
\end{lemma}

\begin{proof}
We first show that, for every $r>0$,
\begin{equation}\label{mean}
 z\in E^\ph_{r,b}
 \quad\Longleftrightarrow\quad
 \exists u\in\UU_\kappa\text{ such that }
 Z_u^z(t)\in U_r,\quad\forall t\in\R.
\end{equation}

Indeed, let $z=(x,y)\in E^\ph_{r,b}$ and take
$h\in\HH_b$ such that
\[
 d(\ph_s(x),\ph_{h(s)}(y))\leq r,
 \qquad\forall s\in\R.
\]
Since $h$ is an increasing homeomorphism of $\R$,
so is the map
\[
 t(s)=\frac{s+h(s)}{2}.
\]
Define $u:\R\to\R$ by
\[
 u(t(s))=\frac{s-h(s)}{2}.
\]
Clearly $u(0)=0$. Given $s_1<s_2$, put
\[
 m=\frac{h(s_2)-h(s_1)}{s_2-s_1}.
\]
Since $b^{-1}\leq m\leq b$, we obtain
\[
 \begin{aligned}
 \left|
 \frac{u(t(s_2))-u(t(s_1))}
 {t(s_2)-t(s_1)}
 \right|
 &=\frac{|1-m|}{1+m}\\
 &\leq\frac{b-1}{b+1}=\kappa.
 \end{aligned}
\]
Thus $u\in\UU_\kappa$. Moreover,
\[
 t(s)+u(t(s))=s,\qquad
 t(s)-u(t(s))=h(s),
\]
and consequently
\[
 Z_u^z(t(s))=(\ph_s(x),\ph_{h(s)}(y))\in U_r
\]
for every $s\in\R$.

Conversely, suppose that there exists $u\in\UU_\kappa$
such that $Z_u^z(t)\in U_r$ for every $t\in\R$.
Since $\kappa<1$, the maps
\[
 A=\mathrm{id}+u,\qquad B=\mathrm{id}-u
\]
are increasing homeomorphisms of $\R$.
Let $h=B\circ A^{-1}$.

For $t_1<t_2$, setting
\[
 p=\frac{u(t_2)-u(t_1)}{t_2-t_1},
\]
we have $|p|\leq\kappa$ and
\[
 \begin{aligned}
 \frac{h(A(t_2))-h(A(t_1))}
 {A(t_2)-A(t_1)}
 &=\frac{B(t_2)-B(t_1)}{A(t_2)-A(t_1)}\\
 &=\frac{1-p}{1+p}\in[b^{-1},b].
 \end{aligned}
\]
Hence $h\in\HH_b$. Since
\[
 d(\ph_{A(t)}(x),\ph_{h(A(t))}(y))
 =d(\ph_{t+u(t)}(x),\ph_{t-u(t)}(y))
 \leq r,
\]
we conclude that $z\in E^\ph_{r,b}$, proving
\eqref{mean}.

We now prove the continuity of $P_\sigma$.
Since $|u(t)|\leq\kappa|t|$ for every
$u\in\UU_\kappa$, the Arzel\`a--Ascoli theorem
and a diagonal argument imply that $\UU_\kappa$
is compact in the topology of uniform convergence
on compact subsets of $\R$. The same holds for
$\UU_\kappa^+$.

For each $N\in\mathbb N$, define
\[
 F_N(z,u)=\max_{0\leq t\leq N}
 a^{-t}q(z(\sigma t,u(t))).
\]
Clearly $F_N$ is continuous. On the other hand,
since $0\leq q\leq1$, we have
\[
 0\leq
 \sup_{t\geq0}a^{-t}q(z(\sigma t,u(t)))
 -F_N(z,u)
 \leq a^{-N}.
\]
Thus the function
\[
 F(z,u)=\sup_{t\geq0}
 a^{-t}q(z(\sigma t,u(t)))
\]
is continuous on $X^2\times\UU_\kappa^+$.
By compactness,
\[
 P_\sigma(z)=\min_{u\in\UU_\kappa^+}F(z,u)
\]
and $P_\sigma$ is continuous.

The symmetry of $P_\sigma$ follows from that of $q$
by replacing $u$ by $-u$. Taking $u=0$, we also
obtain $P_\sigma(x,x)=0$ for every $x\in X$.

It remains to prove \eqref{flowPhi}.
For every $u\in\UU_\kappa$ and $\sigma=\pm1$,
we have
\[
 \begin{aligned}
 \sup_{t\in\R}a^{-|t|}q(Z_u^z(t))
 &\geq\sup_{t\geq0}
 a^{-t}q(z(\sigma t,u(\sigma t)))\\
 &\geq P_\sigma(z).
 \end{aligned}
\]
Consequently,
\[
 \sup_{t\in\R}a^{-|t|}q(Z_u^z(t))
 \geq\max\{P_+(z),P_-(z)\}=\Phi(z).
\]

Conversely, let $u_+,u_-\in\UU_\kappa^+$ attain
the minima defining $P_+(z)$ and $P_-(z)$,
respectively. Define
\[
 u(t)=
 \begin{cases}
 u_+(t),&t\geq0,\\
 u_-(-t),&t<0.
 \end{cases}
\]
Since $u_+(0)=u_-(0)=0$, for $s,t\geq0$ we have
\[
 \begin{aligned}
 |u(t)-u(-s)|
 &\leq |u_+(t)|+|u_-(s)|\\
 &\leq\kappa(t+s).
 \end{aligned}
\]
Thus $u\in\UU_\kappa$ and, by construction,
\[
 \begin{aligned}
 \sup_{t\in\R}a^{-|t|}q(Z_u^z(t))
 &=\max\{P_+(z),P_-(z)\}\\
 &=\Phi(z).
 \end{aligned}
\]
This proves \eqref{flowPhi}.

Finally, if $q=q_r$, it follows from
\eqref{flowPhi} and \eqref{mean} that
\[
 \begin{aligned}
 \Phi(z)=0
 &\Longleftrightarrow
 \exists u\in\UU_\kappa:
 q_r(Z_u^z(t))=0,\quad\forall t\in\R\\
 &\Longleftrightarrow
 \exists u\in\UU_\kappa:
 Z_u^z(t)\in U_r,\quad\forall t\in\R\\
 &\Longleftrightarrow z\in E^\ph_{r,b}.
 \end{aligned}
\]
This completes the proof.
\end{proof}

Having established the continuity of $\Phi$ and
determined its zero set for $q=q_r$, our next step
is to show that $\Phi$ satisfies the functional
equation \eqref{eqB}.

For this purpose, since $q$ vanishes in a neighborhood
of the diagonal, by compactness there exist
$\rho,\tau_0>0$ such that
\begin{equation}\label{middle}
 q(z(t,v))=0
\end{equation}
whenever $z\in U_\rho$, $|t|\leq\tau_0$ and
$|v|\leq\kappa|t|$.

In the particular case $q=q_r$, it suffices to take
$0<\rho<r$ and $\tau_0>0$ satisfying
\[
 \rho+2\omega((1+\kappa)\tau_0)\leq r.
\]

We have the following proposition.

\begin{prop}\label{tailsprop}
Let $z\in U_\rho$, $0<\tau\leq\tau_0$, $\sigma=\pm1$ and $|v|\leq\kappa\tau$. Then
\begin{equation}\label{tailsid}
 M^\tau_\sigma P_\sigma(z)=a^\tau P_\sigma(z),\qquad
 P_{-\sigma}(z(\sigma\tau,v))\leq a^{-\tau}P_{-\sigma}(z).
\end{equation}
Consequently $\Phi$ satisfies \eqref{eqB} and
\begin{align}
 V(z(\tau,v))-V(z)&\geq(a^\tau-1)P_+(z)+(1-a^{-\tau})P_-(z)\notag\\
                  &\geq(1-a^{-\tau})\Phi(z).\label{growth}
\end{align}
\end{prop}
\begin{proof}
Put $z'=z(\sigma\tau,v)$ and let $u$ attain $P_\sigma(z')$. Define
\[
 w(t)=\begin{cases}
 tv/\tau,&0\leq t\leq\tau,\\
 v+u(t-\tau),&t\geq\tau.
 \end{cases}
\]
For $0\leq t\leq\tau\leq t'$ we have
\[
 |w(t')-w(t)|\leq |u(t'-\tau)|+(1-t/\tau)|v|
 \leq\kappa(t'-\tau)+\kappa(\tau-t)=\kappa(t'-t).
\]
The same bound on either subinterval is immediate. Thus $w\in\UU_\kappa^+$ and $z(\sigma(\tau+s),w(\tau+s))=z'(\sigma s,u(s))$ for $s\geq0$. By \eqref{middle},
\[
 P_\sigma(z)\leq\sup_{s\geq0}a^{-\tau-s}q(z'(\sigma s,u(s)))=a^{-\tau}P_\sigma(z').
\]
Conversely, let $u$ attain $P_\sigma(z)$, $v=u(\tau)$ and $w(s)=u(\tau+s)-v$. Then
\[
 P_\sigma(z(\sigma\tau,v))
 \leq\sup_{s\geq0}a^{-s}q(z(\sigma(\tau+s),u(\tau+s)))\leq a^\tau P_\sigma(z).
\]
This proves the equality in \eqref{tailsid}.

For any $|v|\leq\kappa\tau$ put $z'=z(\sigma\tau,v)$ and let $u$ attain $P_{-\sigma}(z)$. Define $w(t)=-tv/\tau$ for $0\leq t\leq\tau$ and $w(\tau+s)=-v+u(s)$ for $s\geq0$. Then
\[
 z'(-\sigma t,w(t))=z(\sigma(\tau-t),(1-t/\tau)v),\qquad 0\leq t\leq\tau .
\]
The cost on this interval vanishes by \eqref{middle} since $|(1-t/\tau)v|\leq\kappa(\tau-t)$. For $s\geq0$,
\[
 z'(-\sigma(\tau+s),w(\tau+s))=z(-\sigma s,u(s)).
\]
Thus $P_{-\sigma}(z')\leq a^{-\tau}P_{-\sigma}(z)$.

Finally choose $v_\sigma$ attaining $M^\tau_\sigma P_\sigma(z)$. Then
\[
 \begin{aligned}
 a^\tau P_\sigma(z)&\leq M^\tau_\sigma\Phi(z)\leq\Phi(z(\sigma\tau,v_\sigma))\\
 &\leq\max\{a^\tau P_\sigma(z),a^{-\tau}P_{-\sigma}(z)\}\leq a^\tau\Phi(z).
 \end{aligned}
\]
The left and right bounds have the same maximum over $\sigma$, namely $a^\tau\Phi(z)$. This proves \eqref{eqB} without interchanging a maximum and a minimum. For every $|v|\leq\kappa\tau$, \eqref{tailsid} yields
\[
 P_+(z(\tau,v))\geq M^\tau_+P_+(z)=a^\tau P_+(z),\qquad
 P_-(z(\tau,v))\leq a^{-\tau}P_-(z).
\]
Subtracting gives \eqref{growth}.
\end{proof}

\begin{proof}[Proof of Theorem~\ref{mainB}]
Suppose $\mu$ is expansive. Let $r$ be an expansivity constant of $\mu$ and take $q=q_r$. By Lemma~\ref{clocks} and \eqref{exactflow}, $\mm(Z(\Phi))=0$. By Proposition~\ref{tailsprop}, \eqref{eqB} holds for all $0<\tau\leq\tau_0$.

Conversely, let $F$ be an $a$-potential for $\varphi$
with parameter $\kappa$ such that $\mu^2(Z(F))=0$.
Choose $\rho,\tau_0>0$ as in Definition~2.2
and fix $0<\tau\leq\tau_0$.

Let $z\in E^\ph_{\rho,b}$. By \eqref{mean} there exists $u\in\UU_\kappa$ such that $z_t=Z_u^z(t)\in U_\rho$ for all $t\in\R$. Put $v_\sigma=u(t+\sigma\tau)-u(t)$. Then $|v_\sigma|\leq\kappa\tau$ and $z_t(\sigma\tau,v_\sigma)=z_{t+\sigma\tau}$. Hence
\[
 a^\tau F(z_t)=\max_\sigma M_\sigma^\tau F(z_t)
 \leq\max_\sigma F(z_{t+\sigma\tau})\leq\sup_s F(z_s).
\]
Putting $S=\sup_t F(z_t)\leq\norm{F}_\infty$ gives $a^\tau S\leq S$, whence $S=0$. In particular $F(z)=0$, so $\mm(E^\ph_{\rho,b})\leq\mm(Z(F))=0$. Apply Lemma~\ref{clocks}.
\end{proof}

\begin{proof}[Proof of Corollary~\ref{sing}]
If $o\in\Fix(\ph)$, taking $h\equiv0$ we have
\begin{equation}\label{zero-clock}
                  \Gamma^\ph_r(o,\HH)=\overline B(o,r),\qquad r>0 .
\end{equation}
Thus $o\notin\supp\mu$ whenever $\mu$ is expansive \cite{CM}. Now apply Theorem~\ref{mainB} with $Y=\supp\mu$.
\end{proof}

\section{Proof of Theorem C}\label{suspensions}

In order to prove Theorem~\ref{mainC}, we first establish
a property of the $a$-potentials for flows which will
be useful in what follows.

Let $\ph$ be a continuous flow on $X$. For $z\in X^2$
and $t,v\in\R$, put
\[
 \alpha_v z=z(0,v),\qquad
 \beta_t z=z(t,0).
\]
Observe that
\[
 \alpha_v\beta_t z=\beta_t\alpha_v z=z(t,v).
\]

The following lemma shows that, if an $a$-potential
satisfies \eqref{eqB} for two different parameters,
then it is locally invariant under the action of
$\alpha$ near the diagonal.

\begin{lemma}\label{twoparam}
Suppose that $F$ is an $a$-potential for $\ph$ for two parameters $0\leq\kappa_1<\kappa_2<1$. Then there are a neighborhood $W$ of the diagonal and $l>0$ such that
\[
                 F(\alpha_w z)=F(z),\qquad z\in W,\quad |w|\leq l .
\]
In particular, near the diagonal, for all sufficiently small $\tau>0$,
\begin{equation}\label{independence}
       F(z(\sigma\tau,v))=F(z(\sigma\tau,0)),\qquad
                         |v|\leq\tau,\quad \sigma=\pm1 .
\end{equation}
\end{lemma}
\begin{proof}
Fix $t>0$ for which both equations hold on $U_\rho$. Suppose $z,\alpha_w z\in U_\rho$ and $|w|\leq(\kappa_2-\kappa_1)t$. Since
\[
       w+[-\kappa_1t,\kappa_1t]\subset[-\kappa_2t,\kappa_2t],
\]
for each $\sigma$ we have
\[
 \begin{aligned}
 M_{\sigma,\kappa_1}^t F(\alpha_w z)
  &=\min_{|v|\leq\kappa_1t}F(z(\sigma t,v+w))\\
  &\geq M_{\sigma,\kappa_2}^t F(z).
 \end{aligned}
\]
Taking maxima gives $a^tF(\alpha_w z)\geq a^tF(z)$. Replacing $z,w$ by $\alpha_w z,-w$ proves the opposite inequality.

By compactness we may take $W=U_{\rho/2}$ and $0<l\leq(\kappa_2-\kappa_1)t$ such that $\alpha_w W\subset U_\rho$ for $|w|\leq l$. For $z\in U_{\rho/4}$ and $0<\tau\leq l$ sufficiently small, $\beta_{\sigma\tau}z\in W$. Apply the first assertion at this point.
\end{proof}

In particular, the same function satisfies \eqref{eqB} for every parameter, including $0$, on a common neighborhood and for the same small steps.

We now turn our attention to suspension flows.
Our first purpose is to show that the restriction
to the section of an $a$-potential for the suspension
flow, with and without changes of time, is an
$a$-potential for the corresponding homeomorphism.

Let $f:X\to X$ be a homeomorphism and let
\[
 S=(X\times[0,1])/{\sim},
\]
where $(x,1)\sim(f(x),0)$, be the suspension of $f$
with constant roof function equal to one.

For $P=[x,s]$, $0\leq s<1$, put
\[
 \pi(P)=s\bmod 1,\qquad i(x)=[x,0].
\]
Recall that the suspension flow is given by
\[
 \psi_t(P)=[f^k(x),s+t-k],
 \qquad k=\lfloor s+t\rfloor.
\]
Thus $[x,s+j]=[f^j(x),s]$ for every $j\in\Z$.

Fix a compatible metric $D$ on $S$. For $z=(P,Q)$
we shall write
\[
 z_{t,v}=(\psi_{t+v}P,\psi_{t-v}Q).
\]

We shall need the following elementary lemma concerning
finite sequences of nonnegative real numbers.

\begin{lemma}\label{interpolate}
Let $b>1$ and $w_m,\ldots,w_k\geq0$, $k-m\geq2$. If
\[
           \max\{w_{j-1},w_{j+1}\}=bw_j,\qquad m<j<k ,
\]
then for every $m<j<k$,
\[
           w_j=\max\{b^{m-j}w_m,b^{j-k}w_k\}.
\]
\end{lemma}
\begin{proof}
Iteration towards each endpoint gives $w_m\leq b^{j-m}w_j$ and $w_k\leq b^{k-j}w_j$. If $w_j=0$ we are done. Otherwise choose a neighbor whose value is $bw_j$. At the next interior index we cannot go back since $b>1$. Continuing in the same direction gives $w_m=b^{j-m}w_j$ or $w_k=b^{k-j}w_j$.
\end{proof}

We are now in a position to obtain one of the
implications in Theorem~\ref{mainC}.

Let $F$ be an $a$-potential for $\psi$ with and
without changes of time and let $H$ be its restriction
to the section. Given $u=(x,y)\in X^2$, consider the
function
\[
 g_u(t)=F([x,t],[y,t]).
\]

By compactness there is $\epsilon>0$ such that for $u\in U_\epsilon$ and $|t|\leq1$, $([x,t],[y,t])$ belongs to the neighborhood where \eqref{eqB} holds for parameter $0$. For every sufficiently large integer $n$, put $w_j=g_u(j/n)$, $-n\leq j\leq n$. Then
\[
 \max\{w_{j-1},w_{j+1}\}=a^{1/n}w_j,\qquad -n<j<n.
\]
Applying Lemma~\ref{interpolate} on $[-n,n]$ at $j=0$ gives
\[
 aH(u)=\max\{g_u(-1),g_u(1)\}=\max\{H(T^{-1}u),H(Tu)\}.
\]
Applying it on $[0,n]$ gives
\[
 g_u(j/n)=\max\{a^{-j/n}H(u),a^{j/n-1}H(Tu)\},\qquad 0<j<n .
\]
By continuity we get \eqref{eqC} for $0\leq s\leq1$.

Conversely, given an $a$-potential $H$ for $f$, we
would like to extend $H$ to an $a$-potential for
the suspension flow $\psi$ with and without changes
of time.

The preceding computation suggests how to define
such an extension on pairs of points at the same
height. We first describe how to extend a function
defined on these pairs to the whole of $S^2$.

For a related construction involving catenary
functions, see \cite[Theorem 6.3]{Cat}.

Denote by $d_\T$ the usual distance on $\T$.
Let $0<\delta<\eta<1/2$ and put

\[
 \chi(t)=\min\{1,(\eta-t)_+/(\eta-\delta)\},\qquad
 d_0(P,Q)=d_\T(\pi(P),\pi(Q)).
\]
If $d_0(P,Q)<\eta$, take $h\in(-\eta,\eta)$ such that $h=\pi(Q)-\pi(P)\bmod 1$. Then
\[
             P'=\psi_{h/2}P,\qquad Q'=\psi_{-h/2}Q,\qquad \pi(P')=\pi(Q').
\]
Given a continuous symmetric function $J$ on $\{(P,Q):\pi(P)=\pi(Q)\}$, define
\begin{equation}\label{ext}
 \widetilde H(P,Q)=
 \begin{cases}
  \chi(|h|)J(P',Q')+1-\chi(|h|),& d_0(P,Q)<\eta,\\
  1,&d_0(P,Q)\geq\eta .
 \end{cases}
\end{equation}
Since $J$ is bounded and $\chi(\eta)=0$, $\widetilde H$ is continuous. Interchanging $P$ and $Q$ changes $h$ to $-h$. Hence $\widetilde H$ is symmetric.

We shall use the following observation. For any $\epsilon>0$, the compact set
\[
 \{([x,s],[y,s]):d(x,y)\geq\epsilon,\ 0\leq s\leq1\}
\]
misses the diagonal. Indeed, at $s=1$ equality implies $f(x)=f(y)$. Since $(P,Q)\mapsto(P',Q')$ is continuous near the diagonal and fixes it pointwise, for $D(P,Q)$ sufficiently small the aligned pair $P'=[x,s]$, $Q'=[y,s]$ satisfies $d(x,y)<\epsilon$.

With the above considerations, we obtain the following
result.

\begin{prop}\label{lift}
Every $a$-potential $H$ for $f$ has an extension as in Theorem~\ref{mainC}. It may be chosen with values in $[0,1]$ if $0\leq H\leq1$.
\end{prop}
\begin{proof}
Choose $r>0$ such that \eqref{eqA} holds for $H$ on $U_r$. Write $u=(x,y)$, $V_j=H(T^ju)$ and $J(u,s)=J([x,s],[y,s])$. For $0\leq s\leq1$ put
\begin{equation}\label{tent}
 J(u,s)=\min\big\{(1-s)V_0+sV_1,\
                         \max\{a^{-s}V_0,a^{s-1}V_1\}\big\}.
\end{equation}

The linear term ensures $J(u,0)=V_0$ and $J(u,1)=V_1=J(Tu,0)$ even when $u\notin U_r$. Thus $J$ is continuous and symmetric on the set of pairs of equal height. Use \eqref{ext} to define $\widetilde H$. Clearly $\widetilde H(i(x),i(y))=H(x,y)$, and \eqref{ext} preserves the range $[0,1]$.

Set $J(u,s+j)=J(T^ju,s)$ for $j\in\Z$. Suppose
\begin{equation}\label{small}
                      T^ju\in U_r\qquad(-1\leq j\leq2).
\end{equation}

Applying \eqref{eqA} at both $T^ju$ and $T^{j+1}u$ gives $a^{-1}V_j\leq V_{j+1}\leq aV_j$ for $-1\leq j\leq1$. For $0\leq s\leq1$ convexity gives
\[
 \begin{aligned}
 a^{-s}V_j&\leq(1-s)V_j+s a^{-1}V_j\leq(1-s)V_j+sV_{j+1},\\
 a^{s-1}V_{j+1}&\leq(1-s)a^{-1}V_{j+1}+sV_{j+1}\leq(1-s)V_j+sV_{j+1}.
 \end{aligned}
\]
Hence the maximum in \eqref{tent} gives $J$ on each of the three intervals.

Let $j\leq t\leq j+1$, $j=-1,0,1$. Iterating the inequalities for $V_j$ we obtain
\[
 a^{-|t-k|}V_k\leq
 \begin{cases}
    a^{k-t}a^{j-k}V_j=a^{j-t}V_j,&-1\leq k\leq j,\\
    a^{t-k}a^{k-j-1}V_{j+1}=a^{t-j-1}V_{j+1},&j+1\leq k\leq2 .
 \end{cases}
\]
Consequently
\[
 J(u,t)=\max_{-1\leq k\leq2}a^{-|t-k|}V_k
       =\max\{a^{-1-t}V_{-1},a^{t-2}V_2\}.
\]

For the last equality apply Lemma~\ref{interpolate} on $[-1,2]$ at $k=0,1$. Indeed,
\[
 a^{-|t-k|}V_k
 \leq\max\{a^{-1-t}V_{-1},a^{t-2}V_2\}
\]
by the triangle inequality. For $0\leq s\leq1$, $0<\tau\leq1$, both $s\pm\tau$ belong to $[-1,2]$. Consequently,
\begin{equation}\label{real}
 \max_{\sigma=\pm1}J(u,s+\sigma\tau)
   =\max\{a^{-1-s+\tau}V_{-1},a^{s+\tau-2}V_2\}=a^\tau J(u,s).
\end{equation}
By the observation above and the uniform continuity of $f^j$, $-1\leq j\leq2$, if $D(P,Q)$ is small then $|h|<\delta/2$ and the aligned bases satisfy \eqref{small}. Take $0<\tau\leq\delta/4$ and $|v|\leq\tau$. The signed difference of the new heights is $h-2v$ and $|h-2v|\leq\delta$. Thus
\[
 \begin{aligned}
 \widetilde H((P,Q)_{\sigma\tau,v})
 &=J(\psi_{(h-2v)/2}\psi_{\sigma\tau+v}P,
          \psi_{-(h-2v)/2}\psi_{\sigma\tau-v}Q)\\
 &=J(\psi_{\sigma\tau}P',\psi_{\sigma\tau}Q')=J(u,s+\sigma\tau).
 \end{aligned}
\]

This proves \eqref{independence} for $\widetilde H$. Now \eqref{real} gives \eqref{eqB} simultaneously for all parameters.
\end{proof}

It remains to show that any two such extensions agree
in a neighborhood of the diagonal.

\begin{proof}[Proof of Theorem~\ref{mainC}]
The restriction satisfies \eqref{eqA} by the calculation following Lemma~\ref{interpolate}. The converse is Proposition~\ref{lift}. Suppose $F_1,F_2$ are potentials as in Theorem~\ref{mainC} with restrictions $H_1,H_2$ agreeing near the diagonal. Take $\epsilon>0$ such that \eqref{eqC} holds for both functions on $U_\epsilon$ and $H_1=H_2$ on $U_\epsilon\cup T(U_\epsilon)$. If $D(P,Q)$ is small, $d(x,y)<\epsilon$ for the aligned pair and Lemma~\ref{twoparam} applies with $w=h/2$. Thus
\[
 \begin{aligned}
 F_1(P,Q)&=F_1(P',Q')=\max\{a^{-s}H_1(u),a^{s-1}H_1(Tu)\}\\
         &=F_2(P',Q')=F_2(P,Q).
 \end{aligned}
\]
Here $u=(x,y)$ and $s$ is the common height of $P',Q'$.
\end{proof}

\begin{remark}\label{oneclock}
A single positive parameter in Theorem~\ref{mainC} does not suffice. In fact, let $b_0>a$ and take a $b_0$-potential $H$ which is positive at pairs arbitrarily close to the diagonal, as in Section~\ref{shift}. Let $G$ be its extension given by Proposition~\ref{lift}. Fix $0<\kappa<1$, and put
\[
         F(P,Q)=e^{-c d_0(P,Q)}G(P,Q),\qquad c=\frac{\log(b_0/a)}{2\kappa}.
\]
For close pairs and small $\tau$ we have $|h|+2\kappa\tau<1/2$. The maximum of $|h-2v|$ over $|v|\leq\kappa\tau$ is $|h|+2\kappa\tau$. By \eqref{independence},
\[
 \max_\sigma M^\tau_{\sigma,\kappa} F(P,Q)
 =e^{-c(|h|+2\kappa\tau)}b_0^\tau G(P,Q)=a^\tau F(P,Q).
\]
But the restriction is $H$, which cannot satisfy \eqref{eqA} with factor $a$.
\end{remark}

We conclude this section with the proof of
Corollary~\ref{invC}. For this purpose, we shall
determine under which conditions a given $a$-potential
for $f$ admits an extension whose zero set has zero
product measure.

In fact, we shall prove a slightly more general result
which does not require the invariance of the measure.

Given $\mu\in\mathcal M(X)$, we denote by $f_*\mu$
the Borel probability measure defined by
\[
 f_*\mu(A)=\mu(f^{-1}(A))
\]
for every Borel subset $A$ of $X$.

\begin{prop}\label{mixedprop}
Let $H$ be an $a$-potential for $f$. It admits an extension as in Theorem~\ref{mainC} with $\mubar^2$-null zero set if and only if for some $\epsilon>0$,
\begin{equation}\label{mixed}
     \big((\mu+f_*\mu)\otimes\mu\big)(Z(H)\cap U_\epsilon)=0.
\end{equation}
\end{prop}
\begin{proof}
Take the extension $\widetilde H$ in Proposition~\ref{lift}.

Let $P=[x,s]$, $Q=[y,t]$, $0\leq s,t<1$. By \eqref{tent}, if $0<l<1$ and $J(u,l)=0$, then $H(u)=H(Tu)=0$. For $-1<l<0$ use $J(u,l)=J(T^{-1}u,1+l)$. Thus
\[
 -1<l<1,\quad J(u,l)=0\quad\Longrightarrow\quad H(u)=0 .
\]
For $|s-t|\leq\delta$ the common height of $P',Q'$ is $(s+t)/2$. For $s-t\geq1-\delta$, write $[x,s]=[f(x),s-1]$. The common height is now $(s+t-1)/2$. By symmetry we get
\[
 \widetilde H(P,Q)=0\quad\Longrightarrow\quad
 \begin{cases}
  H(x,y)=0 &\text{if }|s-t|\leq\delta,\\
  H(f(x),y)=0 &\text{if }s-t\geq1-\delta,\\
  H(f(y),x)=0 &\text{if }t-s\geq1-\delta .
 \end{cases}
\]

These cases exhaust $d_0(P,Q)\leq\delta$. In particular, if $\mm(Z(H))=(f_*\mu\otimes\mu)(Z(H))=0$, Fubini's theorem gives $\mubar^2(Z(\widetilde H))=0$.

Suppose \eqref{mixed} holds. By compactness there exists $d_1>0$ such that for $D(P,Q)\leq d_1$,
\[
 \begin{aligned}
 |s-t|\leq\delta&\ \Longrightarrow\ d(x,y)<\epsilon,\\
 s-t\geq1-\delta&\ \Longrightarrow\ d(f(x),y)<\epsilon.
 \end{aligned}
\]
Indeed, if $[x,s]=[y,t]$ with $s,t\in[0,1]$, the first case gives $s=t$ and $x=y$, and the second gives $(s,t)=(1,0)$ and $f(x)=y$. Put $E=Z(H)\cap U_\epsilon$. The strip $|s-t|\leq\delta$ has area $1-(1-\delta)^2$. The two triangles at the corners each have area $\delta^2/2$. Hence
\[
 \mubar^2(Z(\widetilde H)\cap\{D\leq d_1\})
 \leq(2\delta-\delta^2)\mm(E)+\delta^2(f_*\mu\otimes\mu)(E)=0 .
\]
Put $H^*(P,Q)=\widetilde H(P,Q)+d_0(P,Q)(D(P,Q)-d_1)_+$. This changes neither the restriction nor the values on $\{D\leq d_1\}$. Both equations still hold near the diagonal. Indeed, for $D(P,Q)\leq d_1/2$ and $\tau$ sufficiently small, all adjusted pairs have distance at most $d_1$ by uniform continuity. Outside $\{D\leq d_1\}$ a zero requires $\pi(P)=\pi(Q)$, a null condition since $\pi_*\mubar$ is Lebesgue measure. Thus $\mubar^2(Z(H^*))=0$.

Conversely, let $H^*$ be an extension as in Theorem~\ref{mainC} with $\mubar^2(Z(H^*))=0$. By compactness, choose $\epsilon,c>0$, $c<1/2$, so that for $z=(i(x'),i(y))$ with $(x',y)\in U_\epsilon$ and $|s|\leq c$, equation \eqref{eqB} with parameter $0$ applies at $z$ for steps $0<|s|\leq c$, and Lemma~\ref{twoparam} applies at $z_{s,0}$ for $|w|\leq c$. If $H(x',y)=0$, then $H^*(z_{s,0})=0$. For $|\alpha|,|\beta|<c$ put $s=(\alpha+\beta)/2$ and $w=(\alpha-\beta)/2$. It follows that
\[
 H^*([x',\alpha],[y,\beta])=H^*(z_{s,w})=H^*(z_{s,0})=0.
\]
Put $E=Z(H)\cap U_\epsilon$.

For $-c<\alpha<0$ write $[f(x),\alpha]=[x,1+\alpha]$. Integrating over $(0,c)^2$ and $(-c,0)\times(0,c)$ gives
\[
  0=\mubar^2(Z(H^*))\geq c^2\big((\mu+f_*\mu)\otimes\mu\big)(E)\geq0 .\qedhere
\]
\end{proof}

\begin{proof}[Proof of Corollary~\ref{invC}]
By Proposition~\ref{mixedprop}, $H$ admits an extension
$F$ as in Theorem~\ref{mainC} with $\mubar^2(Z(F))=0$
if and only if there exists $\epsilon>0$ such that
\[
 \big((\mu+f_*\mu)\otimes\mu\big)
 (Z(H)\cap U_\epsilon)=0.
\]
Since $\mu$ is $f$-invariant, we have $f_*\mu=\mu$
and consequently
\[
 (\mu+f_*\mu)\otimes\mu=2\mu^2.
\]
Hence the above condition is equivalent to
\[
 \mu^2(Z(H)\cap U_\epsilon)=0,
\]
which proves the result.
\end{proof}

\section{Lyapunov functions and examples}\label{examples}

In this section we shall illustrate the constructions given
in the proofs of Theorems~\ref{mainA} and~\ref{mainB}.
We shall also see how these constructions are related to
the Lyapunov functions considered by Lewowicz \cite{Lew}.

\subsection{Lyapunov functions of Lewowicz type}\label{lyap}

Recall that in the proof of Theorem~\ref{mainB} we obtained
the functions
\[
 \Phi=\max\{P_+,P_-\},\qquad V=P_+-P_-.
\]
As we have seen, the latter satisfies a Lyapunov type
inequality. A natural question is whether a similar
construction can be carried out starting from an arbitrary
$a$-potential.

In order to answer this question, we introduce the following
notation.

For a homeomorphism let $DW=W\circ T-W$. For a flow and
$0\leq\kappa<1$, we put
\[
 D_tW(z)=\min_{|v|\leq\kappa t}
 \{W(z(t,v))-W(z)\}.
\]
In the discrete case we write $D_1W=DW$. 

For $\Phi$ in \eqref{tails} the function $V=P_+-P_-$ satisfies, on $U_\rho$ and for $0<t\leq\tau_0$,
\begin{equation}\label{zt}
 D_tV\geq(1-a^{-t})\Phi,\qquad D_tV(z)=0\ \Longleftrightarrow\ \Phi(z)=0 .
\end{equation}
Indeed, the inequality follows from \eqref{growth}. If $\Phi(z)=0$, take $u$ attaining the minimum in \eqref{flowPhi}. Put $z'=Z_u^z(t)$ and $w(s)=u(t+s)-u(t)$. Then $w\in\UU_\kappa$ and
\[
 q(Z_w^{z'}(s))=q(Z_u^z(t+s))=0,\qquad s\in\R .
\]
Thus $\Phi(z')=0$ and $0\leq D_tV(z)\leq V(z')-V(z)=0$.

The following proposition shows that the above procedure
can be extended to arbitrary $a$-potentials, both for
homeomorphisms and flows.

\begin{prop}\label{frompotential}
Let $H$ be an $a$-potential for a homeomorphism or a flow. There exists a continuous symmetric function $W:X^2\to\R$ vanishing on the diagonal such that, near the diagonal,
\begin{equation}\label{increase}
 |W|\leq H,\qquad D_t W\geq(1-a^{-t})H,\qquad
 D_tW(z)=0\ \Longleftrightarrow\ H(z)=0 .
\end{equation}
Here $t=1$ for a homeomorphism. For a flow the same $W$ works for every sufficiently small $t>0$.
\end{prop}

\begin{proof}
Write $S^\sigma_t(z)=\{z(\sigma t,v):|v|\leq\kappa t\}$ for a flow and $S^\sigma_n(z)=\{T^{\sigma n}z\}$ for a homeomorphism. In either case put
\[
 M_\sigma^t G(z)=\min_{y\in S^\sigma_t(z)}G(y),\qquad M_\sigma^0G=G .
\]
We shall use
\begin{equation}\label{composition}
 M_\sigma^{s+t}G=M_\sigma^s(M_\sigma^tG),\qquad
 z'\in S^\sigma_t(z)\ \Longrightarrow\ z\in S^{-\sigma}_t(z').
\end{equation}
For flows the first equality follows from the addition of the intervals $[-\kappa s,\kappa s]$ and $[-\kappa t,\kappa t]$. For the second, reverse both times.

Take $h=1$ for a homeomorphism. For a flow choose $h>0$ so that \eqref{eqB} holds for $0<t\leq h$ on a common neighborhood. We choose $h$ and a smaller neighborhood so that the equation holds at all pairs reached from the latter in at most three steps of lengths at most $h$ in either direction. This is possible by compactness since the displacement in each time coordinate is at most $3(1+\kappa)h$. In the discrete case use continuity of $T^j$ for $|j|\leq3$.

Put $A=a^h$ and
\begin{equation}\label{split}
 L_\sigma=\frac{(M_\sigma^h H-A^{-1}H)_+}{A-A^{-1}},
 \qquad W=L_+-L_- .
\end{equation}
These functions are continuous and symmetric. By \eqref{eqA} or \eqref{eqB},
\[
                 \max\{L_+,L_-\}=H
\]
near the diagonal. Also $H$ vanishes on the diagonal. Indeed, at a point where $H$ attains its maximum there, taking zero adjustment bounds both minima by this maximum, whereas their maximum equals $A$ times it. The same argument applies to \eqref{eqA}.

Let $z$ belong to the smaller neighborhood, $0<t\leq h$, $B=a^t$ and $z'\in S^\sigma_t(z)$. We claim that
\begin{equation}\label{directional}
                      L_\sigma(z')\geq B L_\sigma(z).
\end{equation}
If $H(z')>BH(z)$, reverse the step and use \eqref{composition} to get
\[
 M_{-\sigma}^h H(z')\leq M_{-\sigma}^{h-t}H(z)
                 \leq (A/B)H(z)<A H(z').
\]
Hence $M_\sigma^hH(z')=AH(z')$ and $L_\sigma(z')=H(z')>B L_\sigma(z)$.

Suppose $H(z')\leq BH(z)$. We may assume $L_\sigma(z)>0$. For every $y\in S^\sigma_h(z)$ we have
\[
 H(y)\geq M_\sigma^hH(z)>A^{-1}H(z),\qquad
 M_{-\sigma}^h H(y)\leq H(z)<AH(y).
\]
Consequently
\[
 AH(y)=M_\sigma^hH(y)=M_\sigma^t(M_\sigma^{h-t}H)(y)
        \leq(A/B)M_\sigma^tH(y)\leq AH(y).
\]
Thus $M_\sigma^tH(y)=BH(y)$ for every such $y$. Taking minima gives
\[
 M_\sigma^hH(z')\geq M_\sigma^{t+h}H(z)
 =M_\sigma^h(M_\sigma^tH)(z)=B M_\sigma^hH(z).
\]
Subtracting $A^{-1}H(z')\leq BA^{-1}H(z)$ proves \eqref{directional}.

The proof of \eqref{directional} uses the equation at points at most two steps from $z$. Thus, for $z'\in S^+_t(z)$, it applies also from $z'$ to $z$ with the opposite sign. Hence $L_-(z')\leq B^{-1}L_-(z)$ and
\[
 W(z')-W(z)\geq(B-1)L_+(z)+(1-B^{-1})L_-(z)
                        \geq(1-B^{-1})H(z).
\]
If $H(z)=0$, then $M_+^tH(z)=0$. At a minimizing $z'$ we have $H(z')=0$, whence $W(z')=W(z)=0$. This proves \eqref{increase}.
\end{proof}

Observe that in the case of homeomorphisms the construction
given in the proof of Proposition~\ref{frompotential} takes
a particularly simple form. Indeed, for $z$ sufficiently
close to the diagonal, applying \eqref{eqA} at $Tz$ and
$T^{-1}z$, we obtain
\[
 H(Tz)\geq a^{-1}H(z),\qquad
 H(T^{-1}z)\geq a^{-1}H(z).
\]
Consequently, by \eqref{split},
\begin{equation}\label{explicitW}
 W(z)=\frac{H(Tz)-H(T^{-1}z)}{a-a^{-1}}.
\end{equation}

\begin{cor}\label{criterion}
Under the hypotheses of Theorem~\ref{mainA} or Theorem~\ref{mainB}, $\mu$ is expansive if and only if there exist $\rho,\alpha>0$ and a continuous symmetric $W:X^2\to\R$ vanishing on the diagonal such that
\[
 D_tW\geq\alpha |W|\quad\text{on }U_\rho,\qquad
 \mm(U_\rho\cap Z(D_tW))=0 ,
\]
where $t=1$ for a homeomorphism and $t>0$ is some fixed step for a flow.
\end{cor}
\begin{proof}
Necessity follows from Proposition~\ref{frompotential}. For sufficiency take $z\in E_\rho$ and $z_n=T^nz$ in the discrete case. For a flow take $z\in E^\ph_{\rho,b}$, where $b=(1+\kappa)/(1-\kappa)$, and $z_n=Z_u^z(nt)$ as in \eqref{mean}. In either case $z_n\in U_\rho$ and $w_n=W(z_n)$ satisfies
\[
 w_{n+1}-w_n\geq D_tW(z_n)\geq\alpha|w_n|,\qquad
 \alpha\sum_{n=-N}^N |w_n|\leq w_{N+1}-w_{-N}\leq2\norm W_\infty .
\]
Thus $w_n$ is nondecreasing and tends to zero at both ends. It follows that $0\leq D_tW(z)\leq w_1-w_0=0$. Now use \eqref{pairs} or Lemma~\ref{clocks}.
\end{proof}

For a homeomorphism there is also a direct construction using the catenary equation \cite{Cat}. Take $\lambda=(3+\sqrt5)/2$ and put
\begin{equation}\label{cat}
 L(z)=\sum_{j\in\Z}\lambda^{-|j|}q_r(T^jz),\qquad
 V(z)=L(z)-L(T^{-1}z).
\end{equation}
The series converges uniformly and $Z(L)=E_r$. For $j\neq0$,
$\lambda^{-|j-1|}+\lambda^{-|j+1|}=3\lambda^{-|j|}$. At $j=0$ the sum is $2/\lambda$. Therefore
\[
 DV(z)=L(Tz)-2L(z)+L(T^{-1}z)
      =L(z)-(\lambda-\lambda^{-1})q_r(z).
\]
On $U_r$ we have $DV=L$ and $|V|\leq(\lambda-1)L$ since $\lambda^{-1}L\leq L\circ T^{-1}\leq\lambda L$. Thus, whenever $\mm(E_r)=0$, the function $V$ satisfies
the conditions of Corollary~\ref{criterion} with
$\rho=r$ and $\alpha=(\lambda-1)^{-1}$.

\subsection{The bilateral shift}\label{shift}

Let $f(x)_j=x_{j+1}$ on $X=\{0,1\}^{\Z}$, with the fair Bernoulli measure and $d(x,y)=\sup_j2^{-|j|}|x_j-y_j|$. Take $r=1/2$. Then $\Gamma^f_r(x)=\{x\}$ for all $x$. For $z=(x,y)$ put
\[
 m(z)=\min\{|j|:x_j\ne y_j\},\qquad \min\varnothing=\infty .
\]
Only the central coordinate can give distance greater than $1/2$. Thus
\[
 q_{1/2}(T^jz)=\tfrac12\one_{\{x_j\ne y_j\}},\qquad
 H(z)=\Phi_{1/2,a}(z)=\tfrac12 a^{-m(z)},
\]
where $a^{-\infty}=0$. 

Let us now determine the Lyapunov function associated to
$H$ by Proposition~\ref{frompotential}. Since
$H(T^{\pm1}z)\geq a^{-1}H(z)$, we have
\[
 W(z)=\frac{H(Tz)-H(T^{-1}z)}{a-a^{-1}}.
\]

Suppose that the sequences differ only at $n$, where $n\geq2$. The first disagreement moves to $n-1$ under $T$ and to $n+1$ under $T^{-1}$. Hence $W(z)=H(z)$. If they differ only at $-n$, then $W(z)=-H(z)$. If they differ precisely at $n$ and $-n$, then $W(z)=0$ although $H(z)>0$. This example shows that $W$ may vanish at points where
$H$ is positive, even arbitrarily close to the diagonal. For $n\geq3$ in this last case,
\[
 H(T^2z)=a^2H(z),\qquad
 DW(z)=W(Tz)=\frac{a^2-1}{a-a^{-1}}H(z)=aH(z).
\]

Observe that, by the triangle inequality,
\[
\Gamma^f_{r/2}(x)\times\Gamma^f_{r/2}(x)
\subset E_r.
\]
The following example shows that the factor $1/2$
cannot be increased., take instead $X=\{-1,0,1\}^{\Z}$ with the same metric and the uniform Bernoulli measure. For $1\leq r<2$,
\[
 q_r(T^jz)=(2-r)\one_{\{|x_j-y_j|=2\}},\qquad
 \Phi_{r,a}(z)=(2-r)a^{-\min\{|j|:|x_j-y_j|=2\}}.
\]
At each position seven of the nine ordered pairs avoid a difference of two. Hence $\mm(Z(\Phi_{r,a}))=\lim_{N\to\infty}(7/9)^{2N+1}=0$. On the other hand $\Gamma^f_1(0^\Z)=X$. Given $\beta>1/2$, take $r=\max\{1,1/\beta\}<2$. Then $\beta r\geq1$ and $\mu(\Gamma_{\beta r}^f(0^\Z))=1$.

\subsection{Two potentials on the torus}\label{torus}

Denote by $m_j$ the Haar probability on $\T^j=\R^j/\Z^j$. On $\T^2$ consider the automorphism $f([w])=[Aw]$ and the metric $d$ given by
\[
 A=\begin{pmatrix}2&1\\1&1\end{pmatrix},\qquad
 d([w],[v])=\min_{k\in\Z^2}\norm{w-v+k}_\infty .
\]
Let $e_u,e_s$ be orthonormal eigenvectors of $A$ associated to $\lambda=(3+\sqrt5)/2$ and $\lambda^{-1}$, respectively. Write $w=w_ue_u+w_se_s$.

Fix $0<r<1/4$ and $y\in\Gamma^f_r(x)$. For each $n\in\Z$ take $w_n\in[-r,r]^2$ with $[w_n]=f^ny-f^nx$. Since
\[
 w_{n+1}-Aw_n\in\Z^2,\qquad
 \norm{w_{n+1}-Aw_n}_\infty\leq r+3r<1,
\]
we have $w_n=A^nw_0$. Thus $\lambda^{2n}|(w_0)_u|^2+\lambda^{-2n}|(w_0)_s|^2=\norm{w_n}_2^2\leq2r^2$. Letting $n\to\pm\infty$ we obtain $w_0=0$. Hence $\Gamma^f_r(x)=\{x\}$ and $m_2$ is expansive.

\emph{Using the iterates.} For the rest of this subsection take $r=1/20$. For $[w]=y-x$ put
\[
 q_j(w)=\left(\min_{k\in\Z^2}\norm{A^jw+k}_\infty-r\right)_+
       =(d(f^jx,f^jy)-r)_+ .
\]

As $A^j\Z^2=\Z^2$, $q_j$ is independent of the lift. Since the diameter is $1/2$, the functions in \eqref{can} and \eqref{cat} are
\begin{equation}\label{orbtor}
 \Phi_o(x,y)=\sup_{j\in\Z}\lambda^{-|j|}q_j(w),\qquad
 L_o(x,y)=\sum_{j\in\Z}\lambda^{-|j|}q_j(w).
\end{equation}
Thus $\Phi_o$ satisfies \eqref{eqA} with $a=\lambda$, and $V_o=L_o-L_o\circ T^{-1}$ satisfies $DV_o=L_o$ on $U_r$. Both $\Phi_o$ and $L_o$ vanish precisely on the diagonal.

\emph{Using the splitting of the plane.} Put $N(w)=\max\{|w_u|,|w_s|\}$ and
\[
              \Phi_g(x,y)=\min_{[w]=y-x}N(w).
\]
This is a compatible quotient metric (see \cite[Example 2.7]{Self}). Let $z=(x,y)\in U_r$ and take $w\in[-r,r]^2$ with $[w]=y-x$. For $v=w,Aw,A^{-1}w$ we have $\norm v_2\leq\lambda\sqrt2/20<1/4$. If $k\in\Z^2\setminus\{0\}$, then
\[
 N(v)\leq\norm v_2<1/4<3/(4\sqrt2)<\norm{v+k}_2/\sqrt2\leq N(v+k).
\]
Consequently
\[
 \begin{aligned}
 \Phi_g(Tz)&=\max\{\lambda|w_u|,\lambda^{-1}|w_s|\},\\
 \Phi_g(T^{-1}z)&=\max\{\lambda^{-1}|w_u|,\lambda|w_s|\}.
 \end{aligned}
\]
The maximum is $\lambda\Phi_g(z)$. In the same coordinates the function $V_g(z)=|w_u|-|w_s|$ satisfies
\[
              DV_g(z)=(\lambda-1)|w_u|+(1-\lambda^{-1})|w_s|.
\]
To define $V_g$ on the whole torus product, multiply this local formula by a continuous function of $d(x,y)$ equal to one for $d(x,y)\leq3r$ and zero for $d(x,y)\geq1/4$, using the unique lift in $(-1/2,1/2)^2$ on its support. Since $\norm{Aw}_\infty\leq3r$, the displayed identity holds on $U_r$.

Let us compare $V_g$ with the Lyapunov function $W_g$
obtained from $\Phi_g$ by Proposition~\ref{frompotential}.
For $z$ sufficiently close to the diagonal and
$0<\lambda^2|w_s|\leq |w_u|$, we have
\[
 \Phi_g(Tz)=\lambda|w_u|,\qquad
 \Phi_g(T^{-1}z)=\lambda^{-1}|w_u|.
\]
Hence, by \eqref{explicitW},
\[
 W_g(z)=|w_u|\ne |w_u|-|w_s|=V_g(z).
\]
Thus, a given potential may give rise to different Lyapunov
functions satisfying \eqref{increase}.

\emph{Comparison.} Put $c=\norm{e_u}_\infty$ and
\[
 t_j=\frac{1}{2c\lambda^j},\qquad x_j=[t_je_u],\qquad y_j=[(t_j/2)e_u],\qquad j\geq1 .
\]
We compute $\Phi_o$ at both points. For $u=1/2$ or $1/4$ let $w=u e_u/(c\lambda^j)$. If $k\leq j$, then $\norm{A^kw}_\infty=\lambda^{k-j}u\leq1/2$. Hence
\[
 \lambda^{j-|k|}q_k(w)
 \leq\lambda^{j-k}(\lambda^{k-j}u-r)_+
 =(u-\lambda^{j-k}r)_+\leq u-r,
\]
with equality at $k=j$. For $k>j$,
\[
 \lambda^{j-|k|}q_k(w)\leq\lambda^{-1}(1/2-r)<1/4-r .
\]
Therefore
\[
 \Phi_o(0,x_j)=\lambda^{-j}(1/2-r),\qquad
 \Phi_o(0,y_j)=\lambda^{-j}(1/4-r).
\]
Since $x_j-y_j=y_j$, we get
\[
 \Phi_o(0,x_j)-\Phi_o(0,y_j)-\Phi_o(y_j,x_j)=r\lambda^{-j}>0 .
\]
Thus $\Phi_o$ fails the triangle inequality on arbitrarily small triples. For large $j$, $\Phi_g(0,x_j)=t_j$ and $\Phi_g(0,y_j)=t_j/2$. The corresponding quotients are $c(1-2r)$ and $c(1-4r)$. In particular $\Phi_o/\Phi_g$ has no limit at the origin even along the unstable direction.

\subsection{A distal skew translation}

Let $m$ be Haar probability on $\mathbb T=\mathbb R/\mathbb Z$.
Fix $\alpha\notin\mathbb Q$ and consider
\[
 f_\alpha(x,y)=(x+\alpha,y+x)
 \qquad\text{on }\mathbb T^2,
\]
with the maximum metric. This homeomorphism is distal and admits an
expansive invariant probability, namely $m\otimes m$. More generally,
a Borel probability $\mu$ is expansive for $f_\alpha$ if and only if
its first marginal is nonatomic. This answers \cite[Exercise~1.51]{MS}.

For $p=(x,y)$ and $q=(x',y')$, put $u=x'-x$ and $v=y'-y$ in
$\mathbb T$. Then $f_\alpha^n(q)-f_\alpha^n(p)=(u,v+nu)$ for all
$n\in\mathbb Z$. If $u\ne0$, the distance of the iterates is at least
$\|u\|_{\mathbb T}$, where $\|\cdot\|_{\mathbb T}$ denotes distance to
$0$ in $\mathbb T$. If $u=0$, the distance is constant and equal to
$\|v\|_{\mathbb T}$. Thus $f_\alpha$ is distal.

Fix $a>1$ and $0<r<1/3$. The potential from the proof of
Theorem~\ref{mainA} takes the form
\[
 \Phi_{r,a}(p,q)=
 \sup_{n\in\mathbb Z}a^{-|n|}
 \bigl(\max\{\|u\|_{\mathbb T},\|v+nu\|_{\mathbb T}\}-r\bigr)_+ .
\]
The discounted tails tend uniformly to zero. For $d(p,q)\le r$,
the $n=0$ term vanishes, and
$\min\{|n-1|,|n+1|\}=|n|-1$ for $n\ne0$ gives \eqref{eqA}
by shifting the index.

We claim that
\[
 \Phi_{r,a}(p,q)=0
 \quad\Longleftrightarrow\quad
 x=x'\ \text{ and }\ \|y'-y\|_{\mathbb T}\le r .
\]
Indeed, if the potential vanishes, choose the representative
$w_n\in[-r,r]^2$ of $(u,v+nu)$ for each $n\in\mathbb Z$. For
$A=\left(\begin{smallmatrix}1&0\\1&1\end{smallmatrix}\right)$,
the vector $w_{n+1}-Aw_n$ has integer coordinates and supremum
norm at most $3r<1$, so it is zero. Thus, writing $w_0=(s,t)$,
we have $w_n=(s,t+ns)$ for every $n$. Boundedness forces $s=0$.
The converse follows from the same orbit-difference formula.

Let $W$ be the Lyapunov function associated to
$\Phi_{r,a}$ by Proposition~\ref{frompotential}.
By \eqref{explicitW}, near the diagonal we have
\[
 W(p,q)=
 \frac{\Phi_{r,a}(f_\alpha(p),f_\alpha(q))-
 \Phi_{r,a}(f_\alpha^{-1}(p),f_\alpha^{-1}(q))}
 {a-a^{-1}}.
\]
Moreover, it follows from \eqref{increase} that, for
$p=(x,y)$ and $q=(x',y')$ sufficiently close,
\[
 DW(p,q)=0\quad\Longleftrightarrow\quad x=x'.
\]

If the first marginal of $\mu$ is nonatomic, each section of
$Z(\Phi_{r,a})$ is contained in a vertical fiber of $\mu$-measure
zero. Fubini's theorem and Theorem~\ref{mainA} give expansivity.
Conversely, if the first marginal has an atom, the corresponding
vertical fiber has positive $\mu$-measure. At every positive radius
that fiber is covered by finitely many dynamical balls centered on
it, since the distance between two points on the same fiber stays
constant. At least one such ball has positive measure.

In particular, $m\otimes m$ is expansive and is invariant under
$f_\alpha$, which preserves Haar measure. The measure
$m\otimes\delta_0$ is also expansive, but is not invariant.

\subsection{A diagonal flow}\label{diagonalflow}
Let $G=\mathrm{PSL}(2,\R)$ and let $\Gamma$ be a discrete subgroup with $X=\Gamma\backslash G$ compact. On $X$ take normalized Haar measure and the flow $\ph_t(P)=PA_t$, where $A_t=\operatorname{diag}(e^{t/2},e^{-t/2})$ (see \cite[Chapter 2]{FH}). The stabilizers are discrete, so the flow has no singularities. Take $a=e$ and $0<\kappa<1$.

For $P,Q$ close write $Q=Pg(s,b,c)$, where
\[
 g(s,b,c)=\begin{pmatrix}
 e^s\sqrt{1+bc}& b\\ c&e^{-s}\sqrt{1+bc}
 \end{pmatrix},\qquad N=\max\{|s|,|b|,|c|\}.
\]
These are coordinates near the identity. Choose $0<\epsilon<1$ so that the representation is unique for $N\leq\epsilon$, uniformly in $P$. Indeed, take a compact $K\subset G$ with $\Gamma K=G$. If $P=\Gamma k$, $k\in K$, and $Pg=Pg'$, then $kg(g')^{-1}k^{-1}\in\Gamma$. By compactness of $K$ and discreteness of $\Gamma$ this element is the identity for $g,g'$ sufficiently close to the identity. Since $(P,g)\mapsto(P,Pg)$ is a local diffeomorphism, the open box gives a neighborhood of the diagonal.

Put $q=(2N/\epsilon-1)_+$ on the box and $q=1$ outside. This function is continuous and symmetric since $g(s,b,c)^{-1}=g(-s,-b,-c)$. For $z=(P,Q)$ the relative element of $z(t,v)$ is
\begin{equation}\label{diagonalaction}
       A_{-t-v}g(s,b,c)A_{t-v}=g(s-v,e^{-t}b,e^tc).
\end{equation}
We claim that for $N\leq\epsilon/2$,
\begin{equation}\label{explicitflow}
                P_+(z)=|c|/\epsilon,\qquad P_-(z)=|b|/\epsilon .
\end{equation}
If $c\ne0$, put $T=\log(\epsilon/|c|)$. For any $u\in\UU_\kappa^+$ the path $(s-u(t),e^{-t}b,e^tc)$ first meets the boundary at some $t_*\leq T$. There $q=1$, so the supremum in \eqref{tails} is at least $e^{-t_*}\geq e^{-T}$. For $u=0$ and $0\leq t\leq T$,
\[
 e^{-t}q(z(t,0))=e^{-t}(2e^t|c|/\epsilon-1)_+
                  \leq |c|/\epsilon=e^{-T}.
\]
For $t\geq T$ use $q\leq1$. If $c=0$, taking $u=0$ gives zero cost. In negative time the roles of $b$ and $c$ are interchanged. Thus for $N\leq\epsilon/2$,
\[
       \Phi(P,Q)=\frac{\max\{|b|,|c|\}}{\epsilon},\qquad
       V(P,Q)=\frac{|c|-|b|}{\epsilon}.
\]
Since $\Phi\geq q$, the zero set of $\Phi(P,\cdot)$ is the arc $\{\ph_l P:|l|\leq\epsilon\}$, of Haar measure zero. For $N\leq\epsilon/4$, $0<t\leq\min\{\log 2,\epsilon/4\}$ and $|v|\leq\kappa t$, the coordinates in \eqref{diagonalaction} have modulus at most $\epsilon/2$. Hence
\[
 D_tV(z)=V(z(t,v))-V(z)=\frac{(e^t-1)|c|+(1-e^{-t})|b|}{\epsilon}.
\]

Let us see how the construction given in the proof of
Proposition~\ref{frompotential} applies to this example.
Take $c=0$ and let $h>0$ be sufficiently small. By
\eqref{diagonalaction}, near the diagonal we have
\[
 M_+^h\Phi(z)=e^{-h}\Phi(z),\qquad
 M_-^h\Phi(z)=e^h\Phi(z).
\]
Consequently, taking $A=e^h$ in \eqref{split}, we obtain
\[
 L_+(z)=0,\qquad L_-(z)=\Phi(z),
\]
and therefore
\[
 W(z)=-\Phi(z)=-\frac{|b|}{\epsilon}=V(z).
\]

For flows the coefficient in Proposition~\ref{frompotential} is sharp. Fix such a $t$ and suppose $|W|\leq\Phi$ and $D_tW\geq C\Phi$ near the diagonal. Take $s=c=0$ and choose $0<|b|\leq\epsilon/4$ so that $z_n=z(nt,0)$ lies in this neighborhood for every $n\geq0$. This is possible by compactness since $z_n$ has coordinates $(0,e^{-nt}b,0)$. Thus $\Phi(z_n)=e^{-nt}\Phi(z)$ and $D_tV(z_n)=(1-e^{-t})\Phi(z_n)$. Since $v=0$ is admissible,
\[
 C\Phi(z)\sum_{n=0}^{m-1}e^{-nt}
 \leq\sum_{n=0}^{m-1}D_tW(z_n)\leq W(z_m)-W(z).
\]
As $|W(z_m)|\leq e^{-mt}\Phi(z)$, we get $C\Phi(z)/(1-e^{-t})\leq-W(z)\leq\Phi(z)$. Hence $C\leq1-e^{-t}$. For any $a>1$, $H=\Phi^{\log a}$ satisfies \eqref{eqB} since positive powers commute with maxima and minima. As $H(z_n)=a^{-nt}H(z)$, the same argument gives $C\leq1-a^{-t}$ with $H$ in place of $\Phi$.

\section{The Lorenz attractor}\label{singular}

In this last section we shall apply the constructions
developed above to the Lorenz attractor. We are particularly
interested in obtaining a Lyapunov function by considering
only one of the coordinates of the flow. We shall also
examine the role played by the changes of time in a
neighborhood of a singularity.

Let $\ph$ be the Lorenz flow and $\Lambda$ its classical
transitive attractor with the Euclidean distance. Take a bounded trapping neighborhood $U$ such that $\Lambda=\bigcap_{t\geq0}\ph_t U$. Write $\ph_t p=(X_p(t),Y_p(t),Z_p(t))$ and $o=(0,0,0)$. Recall that
\[
 \dot X=10(Y-X),\qquad \dot Y=X(28-Z)-Y,\qquad
 \dot Z=XY-\tfrac83 Z .
\]

Write $\orb(p)=\ph_\R(p)$. By Tucker \cite{Tu}, $\Lambda$ is singular-hyperbolic and contains $o$. We use the following consequence of expansivity in the sense of Komuro \cite[Theorem A and Corollary 4]{APPV}. There exists $0<\delta<\diam\Lambda$ such that for every increasing homeomorphism $h\in\HH$,
\begin{equation}\label{kom}
 d(\ph_t p,\ph_{h(t)}p')\leq\delta\quad(t\in\R)
        \quad\Longrightarrow\quad p'\in\orb(p).
\end{equation}

\subsection{Observation of the first coordinate}

\begin{prop}\label{scalar}
Let $a>1$. There are $r,\rho,\tau_0>0$ and $\kappa_0\in(0,1)$ such that for every $0<\kappa\leq\kappa_0$, taking
\[
 q(p,p')=\min\{1,(|X_p(0)-X_{p'}(0)|-r)_+\}
\]
in \eqref{tails}, $\Phi$ satisfies \eqref{eqB} on $U_\rho$ for $0<\tau\leq\tau_0$ and
\begin{equation}\label{separation}
 \{p'\in\Lambda:\Phi(p,p')=0\}\subset\orb(p)\qquad(p\in\Lambda).
\end{equation}
In particular $V(z(\tau,v))>V(z)$ for $z=(p,p')\in U_\rho$, $p'\notin\orb(p)$, $0<\tau\leq\tau_0$ and $|v|\leq\kappa\tau$.
\end{prop}
\begin{proof}
Suppose $X_p=X_{p'}$ on $[0,1]$. Since
\[
 Y=X+\dot X/10,\qquad Z=28-(\dot Y+Y)/X\quad(X\ne0),
\]
uniqueness gives $p=p'$ if $X_p$ is nonzero at some interior time (cf.\ \cite[Section 2.3]{Obs}). Otherwise $X=Y=0$ on $[0,1]$. By uniqueness both trajectories lie on the invariant $Z$-axis, where $Z(t)=Z(0)e^{-8t/3}$ for all $t\in\R$. As both trajectories are bounded for $t<0$, $Z(0)=0$ and $p=p'=o$. Thus the continuous map $\Lambda\to C[0,1]$, $p\mapsto X_p|_{[0,1]}$, is one-to-one. By compactness,
\[
 m=\min_{\substack{p,p'\in\Lambda\\d(p,p')\geq\delta}}
       \max_{0\leq s\leq1}|X_p(s)-X_{p'}(s)|>0,\qquad
 K=\max_{p\in\Lambda}|\dot X_p(0)|>0.
\]
Indeed, the maximum defining $m$ depends continuously on $(p,p')$ and cannot vanish on the compact set $d(p,p')\geq\delta$. By invariance $|\dot X_p(s)|\leq K$ for all $s\in\R$ and $p\in\Lambda$. Choose $r>0$, $0<\kappa_0<1$ and $\rho,\tau_0>0$ such that
\begin{equation}\label{params}
                 r+2K\kappa_0<m,\qquad \rho+2K\tau_0\leq r .
\end{equation}

Let $0<\kappa\leq\kappa_0$. For $d(p,p')\leq\rho$, $|t|\leq\tau_0$ and $|v|\leq\kappa|t|$,
\[
 |X_p(t+v)-X_{p'}(t-v)|
 \leq\rho+K(|t+v|+|t-v|)=\rho+2K|t|\leq r.
\]
This proves \eqref{middle}. Hence \eqref{eqB} follows from Proposition~\ref{tailsprop}.

Let $\Phi(p,p')=0$. By \eqref{flowPhi} choose $u\in\UU_\kappa$ such that
$|X_p(t+u(t))-X_{p'}(t-u(t))|\leq r$ for all $t\in\R$. Put
$(p_t,p'_t)=Z_u^{(p,p')}(t)$ and $\Delta=u(t+s)-u(t)$. For $0\leq s\leq1$,
\[
 \begin{aligned}
 \ph_{s+\Delta}p_t&=\ph_{t+s+u(t+s)}p=p_{t+s},\\
 \ph_{s-\Delta}p'_t&=\ph_{t+s-u(t+s)}p'=p'_{t+s}.
 \end{aligned}
\]
Since $|\Delta|\leq\kappa s$,
\[
 \begin{aligned}
 |X_{p_t}(s)-X_{p'_t}(s)|
 &\leq |X_{p_t}(s+\Delta)-X_{p'_t}(s-\Delta)|+2K|\Delta|\\
 &=|X_{p_{t+s}}(0)-X_{p'_{t+s}}(0)|+2K|\Delta|\\
 &\leq r+2K\kappa s<m.
 \end{aligned}
\]
If $d(p_t,p'_t)\geq\delta$, the maximum over $0\leq s\leq1$ would be at least $m$. Thus $d(p_t,p'_t)<\delta$ for all $t$. As in \eqref{mean}, $h=(\mathrm{id}-u)\circ(\mathrm{id}+u)^{-1}\in\HH_b$. Since $v=t+u(t)$ ranges over $\R$,
\[
 d(\ph_v p,\ph_{h(v)}p')=d(p_t,p'_t)<\delta\qquad(v\in\R).
\]
Now \eqref{kom} gives $p'\in\orb(p)$. The strict inequality follows from \eqref{growth}.
\end{proof}

If $\nu$ is expansive for $\ph|_\Lambda$, then $\nu\{p':\Phi(p,p')=0\}=0$ for every $p$. Indeed, take an expansivity constant $\epsilon$ and $l>0$ with $\omega(l)<\epsilon$. The compact arcs $\ph_{[nl,(n+1)l]}p$, $n\in\Z$, cover $\orb(p)$ and are contained in $\Gamma^\ph_\epsilon(\ph_{nl}p,\HH)$ by the identity change of time. Apply \eqref{separation}.

\subsection{Growth along the unstable manifold}
Fix the parameters in \eqref{params} and $0<\kappa\leq\kappa_0$. For $p\in\Lambda$ put $Q_p(s)=\min\{1,(|X_p(s)|-r)_+\}$. Then
\begin{equation}\label{singcost}
 P_\sigma(o,p)=\sup_{s\geq0}a^{-s/(1-\kappa)}Q_p(\sigma s).
\end{equation}
Indeed, for $u\in\UU_\kappa^+$, $g(t)=t-\sigma u(t)$ is an increasing homeomorphism of $[0,\infty)$ and $g^{-1}(s)\leq s/(1-\kappa)$. Hence
\[
 \sup_{t\geq0}a^{-t}Q_p(\sigma t-u(t))
 =\sup_{s\geq0}a^{-g^{-1}(s)}Q_p(\sigma s)
 \geq\sup_{s\geq0}a^{-s/(1-\kappa)}Q_p(\sigma s),
\]
with equality for $u(t)=\sigma\kappa t$.

Take $p\in W^u_{\rm loc}(o)\setminus\{o\}$ so close to $o$ that $\ph_s p\in U\cap\overline B(o,\rho)$ for all $s\leq0$. Then $p\in\ph_t U$ for every $t\geq0$, so $p\in\Lambda$. By \eqref{singcost} and \eqref{separation}, $P_-(o,p)=0$ and $V(o,p)=\Phi(o,p)>0$. For $0<\tau\leq\tau_0$, $|v|\leq\kappa\tau$ we have
\begin{equation}\label{branch}
        V(o,\ph_{\tau-v}p)=a^{(\tau-v)/(1-\kappa)}V(o,p).
\end{equation}
In fact, put $l=\tau-v$. For $0\leq s\leq l$, $|X_p(s)|\leq\rho+2K\tau_0\leq r$. Thus $Q_p(s)=0$ for $s\leq l$, whence $P_-(o,\ph_l p)=0$ by \eqref{singcost} and
\[
 V(o,\ph_l p)=\sup_{s\geq l}a^{-(s-l)/(1-\kappa)}Q_p(s)
             =a^{l/(1-\kappa)}V(o,p).
\]
The minimum factor is $a^\tau$, attained at $v=\kappa\tau$.

In particular $D_\tau V(o,p)=(a^\tau-1)V(o,p)$. Keeping the times equal would give the strictly larger factor $a^{\tau/(1-\kappa)}$ in \eqref{branch}.

Let us now examine the construction given in the proof of
Proposition~\ref{frompotential}. We shall see that the
positive parts appearing in \eqref{split} cannot, in general,
be omitted in the case of flows.

Indeed, since $Q_p(s)=0$ for every $s\leq0$, it follows
from \eqref{singcost} that, for $l\geq0$,
\[
 P_-(o,\ph_{-l}p)=0
\]
and
\[
 \begin{aligned}
 \Phi(o,\ph_{-l}p)
 &=\sup_{s\geq0}a^{-s/(1-\kappa)}Q_p(s-l)\\
 &=\sup_{s\geq l}a^{-s/(1-\kappa)}Q_p(s-l)\\
 &=a^{-l/(1-\kappa)}\Phi(o,p).
 \end{aligned}
\]
Thus, for $0<h\leq\tau_0$ sufficiently small, taking
$l=h+v$ and using \eqref{branch}, we obtain
\[
 \begin{aligned}
 M_+^h\Phi(o,p)
 &=a^h\Phi(o,p),\\
 M_-^h\Phi(o,p)
 &=\min_{|v|\leq\kappa h}
   a^{-(h+v)/(1-\kappa)}\Phi(o,p)\\
 &=a^{-h(1+\kappa)/(1-\kappa)}\Phi(o,p)\\
 &<a^{-h}\Phi(o,p).
 \end{aligned}
\]
Consequently, by \eqref{split},
\[
 L_+(o,p)=\Phi(o,p),\qquad L_-(o,p)=0,
\]
and therefore
\[
 W(o,p)=\Phi(o,p)=V(o,p).
\]

On the other hand, omitting the positive parts in
\eqref{split} would give
\[
 \frac{M_+^h\Phi(o,p)-M_-^h\Phi(o,p)}
 {a^h-a^{-h}}>\Phi(o,p),
\]
contrary to the first inequality in \eqref{increase}.

\subsection{An expansive measure on the attractor}\label{lorenzmeasures}
If $\nu$ has full support on $\Lambda$, then $\nu(\Gamma^\ph_r(o,\HH))=\nu(\overline B(o,r))>0$ for every $r>0$ by \eqref{zero-clock}. We construct an invariant expansive probability on $\Lambda$ supported away from the singularities.

By a smooth cutoff outside a neighborhood of $\overline U$ we may work on a compact manifold. As $\Lambda$ is Lyapunov stable and singular-hyperbolic, hence sectional-hyperbolic in dimension three, it contains a nontrivial homoclinic class \cite[Theorem 1.1]{ALM}. Applying the Birkhoff--Smale theorem \cite[Theorem 6.3.2]{FH} at a transverse homoclinic point of a hyperbolic periodic orbit in this class, we obtain a compact set $C$ in a transverse section in $U$ and an iterate $F:C\to C$ of the return map conjugate to the full two-shift. Let $R:C\to(0,\infty)$ be its continuous return time, not necessarily constant. Then
\[
 H=\{\ph_t p:p\in C,\ 0\leq t\leq R(p)\},\qquad
 \ph_l H=H\subset\bigcap_{t\geq0}\ph_t U=\Lambda\quad(l\in\R).
\]
Indeed, for $p\in C$ let $t_0=0$ and $t_{n+1}-t_n=R(F^np)$, $n\in\Z$. Since $\min_C R>0$,
\[
 t_n\to\pm\infty\quad(n\to\pm\infty),\qquad
 \ph_t p=\ph_{t-t_n}(F^np)\in H\quad(t_n\leq t\leq t_{n+1}).
\]
Thus $H$ is invariant. As $C\subset U$ and $\ph_t U\subset U$ for $t\geq0$, $H\subset U$. Also $H$ is compact and disjoint from $\Fix(\ph)$ by transversality.

Let $\beta$ be the image on $C$ of the fair Bernoulli probability. Then $F_*\beta=\beta$ and $\supp\beta=C$. By transversality the times at which an orbit meets $C$ form a discrete subset of $\R$. Thus $C\cap\orb(x)$ is countable and $\beta(\orb(x))=0$ for every $x\in\Lambda$.

Put $\bar R=\int_C R\dd\beta$ and
\begin{equation}\label{nu}
 \nu(D)=\frac{1}{\bar R}\int_C\int_0^{R(p)}\one_D(\ph_t p)\dd t\dd\beta(p)
                   \qquad(D\subset\Lambda\text{ Borel}).
\end{equation}
For $g\in C(\Lambda)$ and $l>0$, changing variables and using $\ph_{R(p)}p=Fp$, we get
\[
 \begin{aligned}
 \int_0^{R(p)}\!\big(g(\ph_{t+l}p)-g(\ph_t p)\big)\dd t
 &=\int_{R(p)}^{R(p)+l}\!g(\ph_t p)\dd t-\int_0^l g(\ph_t p)\dd t\\
 &=\int_0^l\!\big(g(\ph_t Fp)-g(\ph_t p)\big)\dd t.
 \end{aligned}
\]

Integrating over $C$ and using $F_*\beta=\beta$ gives $\int_\Lambda g\circ\ph_l\dd\nu=\int_\Lambda g\dd\nu$.

Hence $\nu$ is invariant. Let $\pi:C\times[0,1]\to H$ be given by $\pi(p,s)=\ph_{sR(p)}p$. Since $\pi$ is continuous and onto and $R>0$,
\[
 \nu=\pi_*\big((R/\bar R)\beta\otimes ds\big),\qquad
 \supp\nu=\pi(C\times[0,1])=H.
\]
Also $\one_{\orb(x)}(\ph_t p)=\one_{\orb(x)}(p)$. Hence
\[
 \nu(\orb(x))=\bar R^{-1}\int_{C\cap\orb(x)}R\dd\beta=0 \qquad(x\in\Lambda).
\]

For $\Phi$ and $V$ in Proposition~\ref{scalar}, \eqref{separation} and \eqref{zt} give
\[
 \nu\{y:\Phi(x,y)=0\}=\nu\{y:d(x,y)\leq\rho,\ D_\tau V(x,y)=0\}=0
\]
for all $x\in\Lambda$ and $0<\tau\leq\tau_0$.

By Fubini's theorem,
\[
 \nu^2(U_\rho\cap Z(D_\tau V))=0.
\]
Moreover, since $|V|\leq\Phi$, it follows from
\eqref{zt} that
\[
 D_\tau V\geq(1-a^{-\tau})\Phi
 \geq(1-a^{-\tau})|V|
\]
on $U_\rho$. As $\supp\nu=H$ is compact, invariant
and contains no singularities, Corollary~\ref{criterion}
implies that $\nu$ is expansive for the flow on the
whole attractor.

\end{document}